%% file: main.tex
\documentclass[leqno,11pt,a4paper]{amsart}
\usepackage{mh}
\usepackage[mathcal]{eucal}
\usepackage{comment}
\usepackage{array}
\usepackage{stmaryrd}
\usepackage{algorithm}
\usepackage{algpseudocode}
\counterwithout{equation}{section}

\begin{document}

\title{Pseudofree Besse contact spheres and the contact Montgomery-Yang problem}

\author{Baran \c{C}etin}
\author{Michael Huang}
\author{Yijie Pan}

\begin{abstract} 
    We prove that every Besse contact form on the standard contact sphere $(S^{2n+1},\xi_{\on{std}})$ with pseudofree Reeb action has at most $n+2$ exceptional orbits. 
    This is in sharp contrast to the smooth category, where homotopy spheres in dimension $\geq 7$ may admit pseudofree circle actions with arbitrarily many exceptional orbits. 
    For $S^5$, we show this bound can be improved to a sharp value of $3$.
    This answers the contact-geometric analogue of the Montgomery--Yang problem, whose algebraic counterpart was recently resolved by Jo--Park--Park. 
    The proof compares two computations of the Conley-Zehnder indices of each exceptional orbit, one from the filtered symplectic homology of Besse star-shaped domains, and one from the local normal form.
    The comparison implies a structural rigidity of the isotropy orders coming from the tangent weights at each exceptional orbit. 
    On $S^5$, further arithmetic leaves exactly three configurations with $4$ exceptional orbits, and we rule these out by using an additional topological constraint. 
\end{abstract}

\vspace*{-10pt}

\maketitle

\vspace*{-20pt}

\input{introduction}

\input{Reeb_dynamics_and_CZ_index}

\input{CZ_two_ways}

\input{weight_matching}

\input{counting_at_ind}

\newpage

\appendix

\clearpage

\input{computational_tests}

\pagebreak
\bibliographystyle{amsalpha}
\bibliography{standard_bib}

\end{document}

%% file: introduction.tex
\section{Introduction} \label{sec:introduction}

Let $(Y,\alpha)$ be a contact manifold. The contact form $\alpha$ is called \emph{Besse} if all of its Reeb orbits are closed, and \emph{Zoll} if they moreover share a common minimal period. 
The terminology originates from Riemannian geometry, where a metric is called Besse (resp. Zoll) if each of its geodesics is closed (resp. closed with common minimal period), after the monograph \cite{Bes78}. 
Since geodesic flows of $(M,g)$ are exactly Reeb flows on the unit cotangent bundle $(S^*M, \lambda_{\on{can}})$, Besse contact forms generalize Besse metrics. 
Over the past decade, Besse contact manifolds have attracted attention in quantitative contact and symplectic geometry as extremal objects. They are local maximizers of higher systolic ratios \cite{APB14,ABHS18,ALM22}, and are characterized by their spectral invariants \cite{CGM20,GGM21,GRT25}. Recently, Chaidez--Tanny \cite{CT25} showed that any Zoll contact form on the standard contact $5$-sphere is strictly contactomorphic to a scaling of the standard Zoll contact form. 

Unlike in the Zoll case, a Besse Reeb flow may have \emph{exceptional orbits}, orbits whose minimal period is a proper divisor of the common period. 
In this case, the isotropy group of the exceptional orbit is a cyclic group $\mathbb{Z}/k\mathbb{Z}$, and the \emph{isotropy order} of the orbit is the integer $k$. 
We call a Besse Reeb action \emph{pseudofree} if it has finitely many exceptional orbits. 
\begin{example}\label{eg:ellipsoid}
    The model examples of a pseudofree Besse contact manifold are the rational ellipsoids \[ E\left(\frac{1}{k_1},...,\frac{1}{k_{n+1}}\right) \subseteq \mathbb{C}^{n+1},\] where the $k_i$ are pairwise coprime. 
    These arise naturally as the energy surfaces of $n+1$ uncoupled harmonic oscillators with frequencies $k_i$. 
    The exceptional orbits in this case are given exactly by the coordinate axes in which $k_i \geq 2$, with respective isotropy orders $k_i$.  
\end{example}
\noindent
In particular, any linear pseudofree circle action on $S^{2n+1}$ has at most $n +1$ exceptional orbits. 
For general smooth pseudofree circle actions of $S^{2n+1}$, the bound (and in fact, the existence of a bound) depends greatly on dimension. 
On $S^3$, Seifert \cite{Sei33} showed that all circle actions on $S^3$ without fixed points are topologically conjugate to a linear action, so there are at most two exceptional orbits. 
In contrast, Montgomery--Yang \cite{MY71,MY72} showed that there is no such bound for $S^7$. 
More specifically, they showed that any finite set of pairwise coprime integers may be realized as the isotropy orders of exceptional orbits for a pseudofree circle action on a homotopy $7$-sphere. 
Petrie \cite{Pet75} generalized this result to all odd dimensional spheres of dimension $\geq 7$. 
Hence in these large dimensions, smooth topology gives no bound on the number of exceptional orbits. 

Our first main result shows that if this pseudofree circle action comes from a Reeb flow of a contact form, we recover a slightly weaker bound. 

\begin{theorem*}[Main result]\label{thm:main_result}
    Let $\alpha$ be a Besse contact form on the standard contact sphere $(S^{2n+1},\xi_{\on{std}})$ with pseudofree Reeb flow. 
    Then it has at most $n+2$ exceptional Reeb orbits. 
\end{theorem*}

\begin{remark}[Symplectic rigidity]
    Theorem \ref{thm:main_result} is a rigidity statement of a familiar form: a property that is flexible in the smooth category becomes constrained once a symplectic or contact structure is imposed. 
    Here, the constraint manifests in Floer theory. 
    The filtered symplectic homology of a Besse star-shaped domain has rank one at every action \cite{GRT25}, and this forces the Conley-Zehnder indices of exceptional orbits to look like those of an ellipsoid. 
\end{remark}

The discussion above omits one dimension in the smooth category: in dimension $5$, the question is called the Montgomery--Yang problem (MY) and is still open. 

\begin{conjecture*}[Montgomery--Yang problem \cite{MY72,FS87}]\label{conj:MY}
    A smooth pseudofree circle action on $S^5$ has at most three exceptional orbits. 
\end{conjecture*}
\noindent
Passing to the quotient $S^5/S^1$ turns Conjecture \ref{conj:MY} into a question about rational homology $\mathbb{CP}^2$'s with cyclic quotient singularities and simply connected smooth locus \cite{FS85,Kol08}. 
Koll\'ar formulated the algebraic version (AMY) of this question \cite[Conj.~30]{Kol08}, which was recently resolved by Jo--Park--Park \cite{JPP26}. The symplectic version (SMY) remains open \cite[Question~1.9]{JP26}, and the orbifold Boothby-Wang theorem \cite[Theorem 1.2]{KL21} provides a framework to study the subcases of those with cyclic singularities. 
More specifically, any symplectic $\Q$-homology projective plane with cyclic singularities and simply connected smooth locus, up to suitable scaling, can be prequantized to a pseudofree Besse contact $S^5$. 
Therefore, we phrase the contact Montgomery--Yang problem (CMY) as the following. 

\begin{conjecture*}[Contact Montgomery--Yang]\label{conj:contact_MY}
    Let $\alpha$ be a Besse contact form carried by a contact 5-sphere $(S^5, \xi)$ with pseudofree Reeb flow. 
    Then it has at most three exceptional Reeb orbits. 
\end{conjecture*}

\noindent
Theorem \ref{thm:main_result} gives an upper bound of four exceptional orbits in the case of the standard contact structure, but ellipsoids have at most three. Our second result closes this gap and resolves the contact Montgomery--Yang problem for the standard contact structure. 

\begin{theorem*}[Standard Contact Montgomery--Yang]\label{thm:contact_MY}
    Let $\alpha$ be a Besse contact form on the standard contact 5-sphere $(S^5, \xi_{\on{std}})$ with pseudofree Reeb flow. 
    Then it has at most three exceptional Reeb orbits. 
\end{theorem*}
\noindent
The quotient $S^5/S^1$ in the context of Theorem \ref{thm:contact_MY} is moreover a symplectic orbifold, answering \cite[Question~1.9]{JP26} for quotients of Besse contact forms on $(S^5, \xi_{\on{std}})$. We deduce Theorem \ref{thm:contact_MY} from the proof of Theorem \ref{thm:main_result} by adding one topological constraint on the quotient, coming from the first Chern number of the induced principal $S^1$ orbibundle $\pi:S^5\to S^5/S^1$. 

We believe that our argument has fully exploited the rigidity from symplectic homology (see Appendix \ref{sec:computations}), so we expect that the following conjecture would require additional input. 

\begin{conjecture*}\label{conj:dimension 7 and beyond}
    Let $\alpha$ be a Besse contact form on the standard contact sphere $(S^{2n+1}, \xi_{\on{std}})$ with pseudofree Reeb flow. Then it has at most $n+1$ exceptional Reeb orbits. 
\end{conjecture*}
\noindent
In Section \ref{subsec:anomalous configurations}, we describe an algorithm that lists all candidate configurations of $n+2$ exceptional orbits, then in Section \ref{subsec: proof_of_CMY}, we describe a topological constraint which rules these out. 
When $n =1$ and $n=2$, this algorithm is short enough to run by hand, but the complexity grows exponentially, so even at $n = 3$, we use a computer program to find all such configurations. 
With the help of Claude Code, we were able to push Theorem \ref{thm:contact_MY} to the following. 

\begin{theorem*}\label{thm:dimension 7 and beyond}
    Conjecture \ref{conj:dimension 7 and beyond} holds for $n\leq 5$. 
\end{theorem*}

\begin{remark}
    During the preparation of this paper, we noticed that Gathercole-Simeonov claim, without proof, that the standard contact structure limits the number of exceptional orbits \cite[Remark 1.8]{GS26}. Our Theorem \ref{thm:main_result} gives such a bound. We came up with this idea independently, but their paper is the earliest source containing this idea that we could trace.
\end{remark}

\subsection{Algebraic MY vs. symplectic/contact MY}
Here we outline the proof of AMY and discuss similarities and differences with our approach, including why it does not easily generalize to the symplectic/contact problem. 

The full AMY result culminated as the end of a multi-decade program, where the general developments are roughly as follows. 
First, \cite{Sak80,Miy84,KNS89,Meg99,KM99,HK11} show $e_\mathrm{orb}=3-\sum(1-\frac{1}{k_i})\geq 0$ and that the isotropy orders are necessarily pairwise coprime. 
This effectively rules out all configurations with $\geq 4$ singular points except the following anomalous configurations: an infinite family $(2,3,5,p)$, a finite family $(2,3,7,p), 11\leq p\leq 41$, and $(2,3,11,13)$. 
Next, \cite{HK11, HK13, HK14} reduce the problem to rational surfaces with ample canonical line bundle and with only cyclic singularities. 
Finally, \cite{JPP25,JPP26} rule out the remaining cases using Donaldson's diagonalization theorem and the orbifold Bogomolov--Miyaoka--Yau (BMY) inequality. 

For the symplectic/contact problem, one approach is to generalize the above scheme directly. 
At the time of writing this paper, some crucial steps are missing \cite[Question 1.7, 1.8]{JP26}, so our methods provide an alternative approach to this problem. See Table \ref{tab:algebraic_vs_contact_comparison} for a side-by-side comparison. 

\begin{table}[ht]
    \centering
    \small
    \renewcommand{\arraystretch}{1.2}
    \begin{tabular}{@{}>{\centering\arraybackslash}m{2.1cm}
                    >{\centering\arraybackslash}m{4.7cm}
                    >{\centering\arraybackslash}m{2.9cm}
                    >{\centering\arraybackslash}m{4.2cm}@{}}
        \toprule
        Step & Algebraic proof & Known for SMY? & Our proof \\
        \midrule
        Assumption
            & $X$ is a projective surface 
            & $X$ is a symplectic orbifold 
            & $\xi=\xi_{\on{std}}$ \\
        \midrule
        Coprime orders
            & Topology of the smooth locus 
            & Yes 
            & Filtered symplectic homology has rank one 
            \\
        \midrule
        At most four points
            & Coprimality and $e_{\mathrm{orb}}\geq 0$
            & Open 
            & Weight matching \eqref{eq:weight_matching}
            \\
        \midrule
        Anomalous configurations
            & $(2,3,5,p)$; $(2,3,7,p)$ with $11\leq p\leq 41$; $(2,3,11,13)$ 
            & Same list, if $e_{\mathrm{orb}}\geq 0$
            & $(2,3,5,7)$, $(3,4,5,7)$, $(3,5,7,8)$ 
            \\
        \midrule
        Reduction
            & To cyclic singularities, with $X$ rational and $K_X$ ample
            & Not known to us
            & Not needed \\
        \midrule
        Excluding the candidates
            & Donaldson's theorem and the orbifold BMY
            & Donaldson: yes.
            BMY: open 
            & Product condition \eqref{eq:product_constraint}
            \\
        \bottomrule
    \end{tabular}
    \vspace{5mm}
    \caption{The proof of AMY compared with CMY for $\xi_\mathrm{std}$. A discussion on current status of ingredients of SMY is also included. Here $X=S^5/S^1$ is the quotient. }
    \label{tab:algebraic_vs_contact_comparison}
\end{table}

\begin{remark}[Exotic Besse spheres]
    We expect that our approach can be generalized to attack Conjecture \ref{conj:contact_MY} for Besse spheres with exotic $\xi$, which do exist by \cite{Ust99,KvK16}. 
    Since our constraints are built on the structural rigidity of filtered symplectic/contact homology, our approach could fail if $\xi$ is overtwisted. 
    Luckily, contact structures carrying Besse contact forms must be strongly fillable \cite[Proposition 8, Corollary 9]{NP09}, so we expect a similar oscillatory pattern to occur and give an upper bound on the number of exceptional orbits. 
\end{remark}

\begin{question*}
    What is the sharp upper bound of exceptional orbits of pseudofree Besse contact forms on $S^{2n+1}, n\geq 3$, carried by a given exotic contact structure? 
\end{question*}
\noindent
We expect that the upper bounds are not always $n+1$ (c.f. \cite{GS26}). 

\subsection{Pseudo-rotations and the Hofer-Zehnder conjecture}
Besse Reeb flows on $S^{2n+1}$ exhibit behavior which lies on one extreme in terms of the abundance of closed Reeb orbits: every point lies on a closed Reeb orbit. 
On the other extreme is the notion of \emph{Reeb pseudo-rotations}, which are Reeb flows with finitely many prime closed orbits. 
The prototypical examples in this case are the \emph{irrational ellipsoids} 
\[ E\left(a_1,...,a_{n+1}\right) \subseteq \mathbb{C}^{n+1},\]
where now the $a_i$ are linearly independent over $\mathbb{Q}$. 
No Reeb flow on $S^{2n+1}$ with $n \geq 1$ is both of these types, but in either extreme, the closed orbits are expected to look like those of an ellipsoid. 
For Besse contact forms on $(S^{2n+1},\xi_{\on{std}})$ with pseudofree Reeb flow, Conjecture \ref{conj:dimension 7 and beyond} asks that there are at most as many exceptional orbits as on a rational ellipsoid. 
For pseudo-rotations, every known example on the standard contact sphere has the same periodic orbit data as an irrational ellipsoid \cite{CGG26b}, and the analogous conjecture is known as the \emph{Hofer--Zehnder conjecture}.
In fact, the Hofer--Zehnder conjecture is the second part of a broader conjecture regarding the structure of closed Reeb orbits on star-shaped domains.
\begin{conjecture*}[The $n$-or-$\infty$ conjecture \cite{CGG26}]\label{conj:n_or_infty}
Let $M$ be the boundary of a star-shaped domain in $\mathbb{C}^{n+1}$, which we assume to be smooth. Then
\begin{enumerate}[leftmargin=4em, labelwidth=3.5em, labelsep=0.5em, align=right, itemsep=0pt]
    \item[\textup{(C-M)}] \textup{Multiplicity:} the Reeb flow on $M$ has at
    least $n+1$ prime closed orbits;
    \item[\textup{(C-HZ)}] \textup{HZ-conjecture:} the Reeb flow on $M$ has
    exactly $n+1$ prime closed orbits whenever the flow is a Reeb
    pseudo-rotation.
\end{enumerate}
\end{conjecture*}

Both parts of Conjecture \ref{conj:n_or_infty} are known for $S^3$ \cite{CGH16,CGHHL}.
In higher dimensions, the conjecture is open in general. Most results assume that the flow is \emph{dynamically convex}, i.e. each closed Reeb orbit has Conley--Zehnder index at least $n+2$.
Under this assumption, (C-M) was proved for non-degenerate flows by Gutt--Kang \cite{GK16}, following work of Long--Zhu \cite{LZ02} in the convex case, and without the non-degeneracy assumption by \c{C}ineli--Ginzburg--G\"urel \cite{CGG26}.
For non-degenerate and dynamically convex flows, (C-HZ) is known for centrally symmetric domains in all dimensions \cite{CGG26}, and for $S^5$ without the symmetry assumption \cite{CGG26b}.

Although Conjecture \ref{conj:dimension 7 and beyond} and Conjecture \ref{conj:n_or_infty} concern flows at either extreme, the methods used to study them are closely related. 
In particular, our approach shares its main input of constant rank-one filtered symplectic homology with that of \cite{CGG26,CGG26b}.
In both cases, this rigidity forces the indices of the closed orbits to fill out a prescribed sequence of degrees as the action increases. 
One then compares this with how the index of each orbit grows under iteration.
For pseudo-rotations, this comparison relies on an index recurrence theorem, which motivated our approach. 
For Besse flows, it becomes an arithmetic condition \eqref{eq:weight_matching}.

Moreover, in both settings, there are formal solutions to the index constraints with more orbits than conjectured. 
For pseudo-rotations, these are the \emph{formal pseudo-rotations} of \cite{CGG26b}. 
For Besse flows, these are the \emph{anomalous configurations} of Section \ref{subsec:anomalous configurations}. 
In the Besse case, we are able to rule some of these out using the topology of the quotient orbifold $S^{2n+1}/S^1$, which has no analogue in the pseudo-rotation case. 

\subsection{Classification of Besse contact spheres}
This work began as an attempt to extend the theorem of Chaidez--Tanny \cite[Thm. 2]{CT25} from Zoll to Besse contact forms on $(S^5,\xi_{\mathrm{std}})$.
Their proof passes to the Reeb quotient $S^5/S^1$, then identifies the quotient as standard $(\mathbb{CP}^2, \omega_{\on{FS}})$ using Seiberg--Witten theory.
By Boothby--Wang \cite{BW58}, a Zoll contact form on $S^5$ is the prequantization bundle of an integral symplectic $4$-manifold with the homology of $\mathbb{CP}^2$. 

For a Besse contact form the same construction applies, but the quotient $B=S^5/S^1$ is now a symplectic orbifold \cite{KL21} whose singular points correspond to the exceptional Reeb orbits. 
The natural candidates for $B$ are the weighted projective planes $\mathbb{CP}^2(a,b,c)$, the quotients of the rational ellipsoids, and these have at most three singular points.

\begin{conjecture*}[cf.\ \cite{MR23,GRT25}]\label{conj:pseudofree besse implies algebraic}
  Every Besse contact form on the standard contact $5$-sphere $(S^5,\xi_{\on{std}})$ is strictly contactomorphic to the restriction of $\lambda_{\on{std}}$ to the boundary of a rational ellipsoid $E(a_0,a_1,a_2)\subset (\mathbb{C}^3,\lambda_{\on{std}})$, i.e.\ one with $a_i/a_j\in\mathbb{Q}$ for all $i,j$.
\end{conjecture*}
\noindent
The homology of $B$ is that of $\mathbb{CP}^2$, but as the Montgomery--Yang problem shows, the topology of the quotient alone is not known to rule out four or more singular points, and in higher dimensions the analogous bound fails outright. 
Any classification of Besse contact $5$-spheres by their quotients therefore has to first bound the number of exceptional orbits. 
Theorem \ref{thm:contact_MY} provides this bound, and the forced isotropy data gives a starting point for identifying $B$ with a weighted projective plane.
In forthcoming work, the authors plan to use orbifold versions of the pseudoholomorphic curve and Seiberg--Witten techniques of \cite{CT25} (cf. \cite{Chen05}) to resolve this classification.

The above classification would show that every pseudofree Besse contact form on $(S^5,\xi_{\on{std}})$ is the prequantization of some weighted projective plane. In particular, its orbifold quotient, with the induced orbifold K\"ahler form, is symplectomorphic to a rational homology projective plane with quotient singularities, as in \cite{JPP26}. We call such contact forms \emph{algebraic}, and we have also seen such examples carried by exotic contact structures on $S^5$ \cite{Ust99, KvK16}. We do not know any other examples there, or whether our methods still apply, so we ask:

\begin{question*}
    Is there an exotic contact structure on $S^5$ that carries a non-algebraic pseudofree Besse contact form?
\end{question*}
\noindent
We are optimistic that  such examples exist.

\subsection*{Outline}
This concludes Section \ref{sec:introduction}, the introduction. 
In Section \ref{sec:Reeb_dynamics}, we review relevant background on Reeb dynamics and the Conley-Zehnder index for boundaries of star-shaped domains. 
In Sections \ref{sec:CZ_two} and \ref{sec:weight_matching}, we derive the main structural rigidity result used for proving Theorems \ref{thm:main_result} and \ref{thm:contact_MY}.
Finally, in Section \ref{sec:counting}, we prove the main theorems.

\subsection*{AI Disclosure} Claude Opus 5.5/5.6 and ChatGPT Astra 6.3 were used for literature review, figure and table generation, and coding. 
Claude located Theorem \ref{thm:chowla-okada}, which was essential to the argument. 
Claude also suggested Theorem \ref{thm:local-global topological constraints} which simplified our original approach using the orbifold signature formula, although both approaches are viable to prove the main theorems.
The advantage of the current version is that we were able to push the results to higher dimensions. 
Apart from Appendix \ref{sec:computations}, this article contains no AI generated text, but AI tools were used for proofreading. 

\subsection*{Acknowledgements} The authors thank Julian Chaidez for suggesting the original classification problem, and for his guidance throughout, including feedback on an earlier version of this article. MH and YP thank Shira Tanny for providing her insights into this problem and an explanation of her work during a short visit at the IAS. 

MH was partly supported by the NSF under award DMS-2446019. BC, MH, and YP were partly supported by the USI BSF under award 2024157.

%% file: Reeb_dynamics_and_CZ_index.tex
\section{Reeb dynamics and the Conley--Zehnder index}\label{sec:Reeb_dynamics}
In this section, we collect the background on Besse contact forms on the standard
contact sphere. We define the isotropy orders and tangent weights of exceptional
orbits, and recall the properties of the Conley--Zehnder index that we use in
Section~\ref{sec:CZ_two} to compute the indices of these orbits in two ways.

\subsection{Reeb orbits on Besse spheres}

A \textit{contact form} on a closed manifold $Y^{2n+1}$ is a $1$-form $\alpha$ such that $\alpha \wedge (d \alpha)^{n}$ is a positive volume form. 
Equivalently, $d\alpha$ is nondegenerate on the hyperplane field $\xi = \mathrm{ker} \alpha$, which is called the \textit{contact structure}.

\begin{definition}
Let $\alpha$ be a contact form on $Y^{2n+1}$. The \emph{Reeb vector field} of $\alpha$ is the unique vector field $R$ such that
\[ \alpha(R)=1 \quad \text{and} \quad \iota_{R}d\alpha =0. \]
Its flow $\varphi^t$ is called the \emph{Reeb flow}. 
It preserves $\alpha$, hence also the contact structure $\xi$.
\end{definition}

We are interested in contact forms that arise on the boundaries of star-shaped domains in standard symplectic $\mathbb{R}^{2n+2}$.

\begin{definition}
    A \emph{star-shaped domain} is a compact domain $W \subset \mathbb{R}^{2n+2}$ containing $0$ in its interior, with smooth boundary $\partial W $ transverse to the radial vector field $Z = \frac{1}{2} \sum_i (x_i\partial_{x_i} + y_i \partial_{y_i})$.
\end{definition}

Every star-shaped domain inherits the standard symplectic form $\omega_0 = \sum_i dx_i \wedge dy_i$ of $\mathbb{R}^{2n+2}$. 
The radial vector field $Z$ is the Liouville vector field of the standard (radial) Liouville form $\lambda_0 = \frac{1}{2}\sum_i (x_i\, dy_i - y_i\, dx_i)$, i.e. $\iota_Z \omega_0 = \lambda_0$. 
This Liouville form induces a familiar contact structure on the boundary.

\begin{lemma}
Let $W$ be a star-shaped domain. Then the boundary $Y = \partial W$ is a contact manifold with contact form $\alpha = \lambda_0|_{\partial W}$, and $(Y, \ker\alpha)$ is contactomorphic to the standard contact sphere $(S^{2n+1}, \xi_{\mathrm{std}})$. Conversely, let $\alpha$ be a contact form on $S^{2n+1}$ with $\ker\alpha=\xi_{\mathrm{std}}$. Then there is a star-shaped domain $W$ such that $(S^{2n+1},\alpha)$ is strictly contactomorphic to $(\partial W,\lambda_0|_{\partial W})$.
\end{lemma}

\begin{proof}
This is a particular case of the symplectization construction; see e.g.\
\cite{Gei08}. The map $(s,x)\mapsto\sqrt{s}\,x$ identifies the symplectization
$\bigl((0,\infty)\times S^{2n+1},\,s\,\lambda_0|_{S^{2n+1}}\bigr)$ with
$(\mathbb{R}^{2n+2}\setminus\{0\},\lambda_0)$. Under this identification,
boundaries of star-shaped domains are the graphs $\{s=h(x)\}$ of smooth
functions $h>0$, and $\lambda_0$ restricts to $h\,\lambda_0|_{S^{2n+1}}$ on such
a graph. Up to sign, these are exactly the contact forms with kernel
$\xi_{\mathrm{std}}$.
\end{proof}

In view of this lemma, we identify contact forms on
$(S^{2n+1},\xi_{\mathrm{std}})$ with boundaries of star-shaped domains. The
assumption on the contact structure is a genuine restriction; certain Brieskorn
spheres carry Besse contact forms whose contact structures are not standard
\cite{Ust99, KvK16, MR23}.

\begin{definition}
    A \emph{closed Reeb orbit} is a map $\gamma \colon \mathbb{R}/T\mathbb{Z} \to Y$, $\gamma(t) = \varphi^t(p)$, where $p \in Y$ and $T>0$ satisfy $\varphi^T(p)=p$. Such a $T$ is called a \emph{period} of $p$, and the smallest one is its \emph{minimal period}. For $j \geq 1$, the \emph{$j$-th iterate} $\gamma^j$ is the same orbit traversed $j$ times, with period $jT$.
\end{definition}

\begin{definition}
    A contact form on a closed manifold is called \emph{Besse} if every Reeb orbit is closed, and \emph{Zoll} if moreover all Reeb orbits have the same minimal period.
\end{definition}

\begin{example}\label{ex:ellipsoid}
Given a tuple $a= (a_1, \dots, a_{n+1})$ of positive real numbers, we form the ellipsoid
$$E(a) = \left\{ z \in \mathbb{C}^{n+1} \ \mid \ \sum_i \frac{\pi |z_i|^2}{a_i} \leq 1 \right\} \ .$$

 Its boundary is $\partial E(a) = \{H = 1\} \cong S^{2n+1}$, where $H(z) =  \sum_{i} \frac{\pi |z_i|^2}{a_i}$. The corresponding Reeb vector field and Reeb flow are
 \[
 R(z)= \left(\frac{2\pi i}{a_1}z_1 , \dots, \frac{2\pi i}{a_{n+1}}z_{n+1} \right) , \ \text{and} \ \varphi^t(z)= (e^{2\pi i t/a_1}z_1, \dots, e^{2\pi i t/a_{n+1}}z_{n+1} ),
 \]
respectively.
    For an ellipsoid $E(a)$, the intersection of the boundary $\partial E(a)$ with the $i$-th (complex) coordinate axis is a closed orbit of period $a_i$.
    Depending on the ratios $a_i/a_j$, there are two types of behavior: If $\frac{a_i}{a_j} \notin \mathbb{Q}$ for some $i,j$, then the orbits through points with $z_iz_j \neq 0$ are not closed. In particular, the Reeb flow is not Besse.
    If all ratios are rational, then $a_1,\dots ,a_{n+1}$ have a common multiple $T$, and $\varphi^T= \mathrm{id}$. So every orbit is closed and the Reeb flow is Besse.
\end{example}

A priori, the minimal periods of a Besse flow could be unbounded.

\begin{proposition}
    For a given Besse contact form $\alpha$, there exists $T>0$ such that $\varphi^T = \mathrm{id}$.
\end{proposition}

\begin{proof}
Since $\alpha(R) = 1$ and $\iota_R d\alpha = 0$, there is a Riemannian metric on $Y$ for which $R$ has unit length and the Reeb orbits are geodesics~\cite[Lemma~2.2 and the subsequent discussion]{Wad75}. As every Reeb orbit is closed, the flow of $R$ is periodic~\cite[Section~4]{Wad75}.
\end{proof}

\begin{convention}
    From now on, we assume that every Besse form is normalized so that its minimal common period is $1$.
\end{convention}

Thus $\varphi$ defines an action of $S^1 = \mathbb{R}/\mathbb{Z}$ on $Y$, and $\{t \in \mathbb{R} \mid \varphi^t(p) = p\}$ is a closed subgroup of $\mathbb{R}$ containing $\mathbb{Z}$, so
\begin{equation}\label{eq:isotropy_order}
    \{t \in \mathbb{R} \mid \varphi^t(p) = p\} = \tfrac{1}{k(p)}\mathbb{Z} 
\end{equation}

for a unique integer $k(p) \geq 1$. Hence $p$ has isotropy group $\mathbb{Z}/k(p)\mathbb{Z}$ and minimal period $1/k(p)$; in particular, the action is locally free. The integer $k(p)$ is called the \emph{isotropy order} of $p$, or its orbit. By compactness of $S^1$ and $Y$, only finitely many isotropy orders occur.

\begin{definition}
      A point $p$, or its orbit, is called \emph{exceptional} if $k(p) \geq 2$, i.e.\ if its minimal period is strictly less than the common period $1$. The action is \emph{pseudofree} if every exceptional orbit is isolated in $Y$.
\end{definition}

The set of exceptional points is the union of the sets $\mathrm{Fix}(\varphi^{1/q})$ over the finitely many primes $q$ dividing some isotropy order, so it is closed, hence compact. Therefore, in the pseudofree case there are only finitely many exceptional orbits.

\begin{example}[Rational ellipsoids]\label{ex:rational_ell}
Consider the ellipsoid $E(a)$ as in Example \ref{ex:ellipsoid}. Suppose that all ratios $a_i/a_j$ are rational. Then, up to rescaling, we can write $a_i = 1/k_i$ with positive integers $k_1,\dots,k_{n+1}$ and $\mathrm{gcd}\{k_1,\dots,k_{n+1}\}=1$. 

A point $z$ is fixed by $\varphi^t$ if and only if $k_i t\in\mathbb{Z}$ for all $i$ with $z_i\neq 0$, that is, $t\in \frac{1}{d}\mathbb{Z}$ with $d=\mathrm{gcd}\{k_i \ | \ z_i\neq0\}$.
Hence the isotropy order of $z$ is
    \[
        k(z)=\mathrm{gcd}\{k_i \ | \  z_i\neq 0\}.
    \]
Points with all $z_i\neq0$ have $k(z)=\mathrm{gcd}\{k_1,\dots,k_{n+1}\}=1$, so the minimal common period is $1$, and the orbit on the $i$-th axis has isotropy order $k_i$. If two orders $k_i, k_j$ have a common factor $d>1$, then every point with only $z_i, z_j \neq 0$ has isotropy order divisible by $d$, so these points form a $3$-sphere of exceptional points and the action is not pseudofree. If the $k_i$ are pairwise coprime, then every point with at least two nonzero coordinates has $k(z)=1$. Hence the action is pseudofree if and only if the $k_i$ are pairwise coprime, and in that case the exceptional orbits are exactly the axes with $k_i\geq 2$.

For instance, $E(\frac{1}{2},\frac{1}{3},\frac{1}{5})$ has three exceptional orbits, of isotropy orders $2,3,5$, while for $E(1,\frac{1}{2},\frac{1}{2})$ every point of the $3$-sphere $\{z_1=0\}$ has isotropy $\mathbb{Z}/2\mathbb{Z}$, so these exceptional orbits are not isolated and the action is not pseudofree.
\end{example}

\begin{definition}\label{def:spectrum}
For $T>0$, let
\[Y_T = \mathrm{Fix}(\varphi^T)= \{ p\in Y \ |\ \varphi^T(p)=p \}, \ \text{and }\ S_T= Y_T/S^1,\]
be the set of points lying on closed orbits of period $T$ (not necessarily minimal), and its quotient by the Reeb action.

We define the \emph{action spectrum} of $\alpha$ as \[\mathrm{Spec}(\alpha) = \left\{\int_{\gamma}\alpha \ | \ \gamma \ \text{is a closed Reeb orbit of }\alpha\right\} \]

\end{definition}

Since $\alpha(R)=1$, the action of a closed orbit equals its period.
Hence, 
\[\mathrm{Spec}(\alpha) =  \{ T>0 \ | \ Y_T \neq \varnothing \}. \]

For a Besse form, $Y_T$ can be read off from the isotropy orders.

\begin{lemma}\label{lem:spec_and_Y_T}
Let $\alpha$ be a Besse form. Then $p \in Y_T$ if and only if $Tk(p) \in \mathbb{Z}$. In particular,
\[
\mathrm{Spec}(\alpha) = \{j/k(p) \ | \  p \in Y, \ j \geq1 \} \subset \mathbb{Q}.
\]
\end{lemma}

\begin{proof}
By \eqref{eq:isotropy_order},  $\varphi^T(p) = p$ if and only if $Tk(p) \in \mathbb{Z}$. 

By the first claim, $Y_T \neq \varnothing$ if and only if $T = j/k(p)$ for some $p \in Y$ and some integer $j$, and $T > 0$ forces $j \geq 1$.
\end{proof}

Thus we observe that, for a $T$ in the spectrum,  if $T \in \mathbb{Z}_{>0}$, then $\varphi^T = \mathrm{id}$ since $\varphi^1 = \mathrm{id}$, so $Y_T=Y$, and hence $\mathrm{dim}(Y_T)= 2n+1$ and $\mathrm{dim}(S_T) = 2n$. If $T= j/k$ with $\mathrm{gcd}\{j,k\}=1$ and $k\geq 2$, then $Y_T$ is the set of points whose isotropy order is divisible by $k$, so it consists of exceptional orbits. In the pseudofree case, $Y_T$ is a finite union of exceptional orbits. Each of them is an embedded circle, so $\mathrm{dim}(Y_T) = 1$, and $S_T$ is a finite set of points, so $\mathrm{dim}(S_T) = 0$.

\begin{example}\label{eg:rational_ellipsoid}
    For the rational ellipsoid $Y=\partial E(\frac{1}{2},\frac{1}{3}, \frac{1}{5})$,
\[
\mathrm{Spec}(\alpha) \cap (0,1] = \{1/5,\, 1/3,\, 2/5,\, 1/2,\, 3/5,\, 2/3,\, 4/5,\, 1\}.
\]

Denote by $\gamma_1, \gamma_2, \gamma_3$ the orbits on the three coordinate axes, of isotropy orders $2,3,5$. Then $Y_{\frac{1}{2}} = \gamma_1$, $Y_{\frac{1}{3}} = Y_{\frac{2}{3}} = \gamma_2$, $Y_{\frac{j}{5}} = \gamma_3$ for $1\leq j \leq 4$, and $Y_1 = Y$.
\end{example}

\begin{convention}\label{conv:notation_NandK}
    For a pseudofree Besse form on $ S^{2n+1}$, we denote the exceptional orbits by $\gamma_1, \dots, \gamma_m$ and their isotropy orders by $k_i = k(\gamma_i) \geq 2$. 
   
\end{convention}

\subsection{Dynamics of Besse flows}\label{subsec:dynamics  of besse flows}

By definition, the Reeb vector field $R$ splits the tangent bundle
\[
TY = \mathbb{R}R \oplus \xi
\]
into the flow direction and the directions transverse to it. Since $\alpha \wedge (d \alpha)^{n} > 0$, the form $d \alpha$ is nondegenerate on each fiber $\xi_p$. Hence $(\xi , d\alpha)$ is a symplectic vector bundle of rank $2n$ over $Y^{2n+1}$. It carries the linearized dynamics transverse to the flow.

\begin{lemma}\label{lem:Reeb_splitting}
    For all $t \in \mathbb{R}$ and $p \in Y$, the differential of $\varphi^t$ preserves the splitting above: $d_p\varphi^t$ maps $R(p)$ to $R(\varphi^t(p))$ and restricts to a linear symplectomorphism $(\xi_p, d\alpha) \to (\xi_{\varphi^t(p)}, d\alpha)$.
\end{lemma}
\begin{proof}

By Cartan's formula $\mathcal{L}_R\alpha = d(\alpha(R)) + \iota_R d\alpha = 0$, so the flow preserves $\alpha$, hence also $\xi$ and $d\alpha$. Finally, it preserves $R$, being its flow.
\end{proof}

\begin{definition}\label{lem:returnmap}
    Let $\gamma$ be a closed orbit of period $T$ through $p$. The \emph{linearized flow} along $\gamma$ is the path of linear symplectic maps $d_p\varphi^t |_{\xi_p} \colon \xi_p \to \xi_{\gamma(t)}$, $t\in [0, T]$. Its endpoint
    \[  P_{\gamma} \coloneqq d_p \varphi^T |_{\xi_p} \in \mathrm{Sp}(\xi_p, d\alpha) \]
    is the \emph{linearized return map}. The orbit $\gamma$ is \emph{nondegenerate} if $1$ is not an eigenvalue of $P_{\gamma}$.
\end{definition}

Changing the starting point $p$ along $\gamma$ conjugates $P_{\gamma}$, so its spectrum depends only on $\gamma$.

Let $\gamma$ be an exceptional orbit of isotropy order $k$, and fix $p \in \gamma$. Then $g= \varphi^{1/k}$ fixes $p$ and generates the isotropy group $\mathbb{Z}/k\mathbb{Z}$. Its return map $P_{\gamma} = d_p g|_{\xi_p}$ satisfies $P_{\gamma}^k= \mathrm{id}$, hence generates a finite group of linear symplectic maps, so there is a complex structure $J$ on $\xi_p$ that is compatible with $d\alpha$ and invariant under $P_{\gamma}$. So in a unitary basis

\[P_{\gamma}= \mathrm{diag}(e^{2\pi i w_1/k},\dots, e^{2\pi i w_n/k}), \ \text{where} \ \ w_\ell \in \mathbb{Z}/k\mathbb{Z}.\]
Since the space of such $J$ is contractible, the multiset $\{w_1, \dots, w_n\}$ does not depend on the choice of $J$.

\begin{definition}\label{def:tangent_weights}
    We call the multiset $\{w_1, \dots , w_n\} \subset \mathbb{Z}/k\mathbb{Z}$ the \emph{tangent weights} of $\gamma$.
\end{definition}

\begin{lemma}\label{lem:coprime_weights}
    Let $\gamma$ be an exceptional orbit of isotropy order $k$ with tangent weights $w_1,\dots, w_n$. Then $\gamma$ is isolated among exceptional orbits if and only if $\mathrm{gcd}\{w_\ell,k\}=1 $ for all $\ell$. In that case, the iterate $\gamma^j $ is nondegenerate for every $j\geq1$ with $k \nmid j$.
\end{lemma}
\begin{proof}
Fix $p \in \gamma$. Recall that the set of exceptional points is the union of
the closed, flow-invariant sets $\mathrm{Fix}(\varphi^{1/q})$ over the finitely
many primes $q$ dividing some isotropy order. Such a set contains $\gamma$ if
$q \mid k$, and is disjoint from a neighborhood of $\gamma$ otherwise. Hence
$\gamma$ is isolated if and only if $\mathrm{Fix}(\varphi^{1/q})$ coincides
with $\gamma$ near $\gamma$ for every prime $q \mid k$.

Let $q$ be such a prime. Since $\varphi^{1/q}$ has finite order, it is an
isometry of some Riemannian metric on $Y$, so $\mathrm{Fix}(\varphi^{1/q})$ is a
submanifold. By Lemma \ref{lem:Reeb_splitting}, its tangent space at $p$ is
\[
\mathrm{ker}(d_p\varphi^{1/q} - \mathrm{id})
= \mathbb{R}R(p) \oplus \mathrm{ker}(P_\gamma^{k/q} - \mathrm{id}),
\ \text{and} \ 
P_\gamma^{k/q} = \mathrm{diag}(e^{2\pi i w_1/q}, \dots, e^{2\pi i w_n/q}).
\]
Thus $\mathrm{Fix}(\varphi^{1/q})$ coincides with $\gamma$ near $\gamma$ if and
only if $q \nmid w_\ell$ for all $\ell$. This holds for every prime $q \mid k$ if and
only if $\mathrm{gcd}\{w_\ell, k\} = 1$ for all $\ell$.

In that case, if $k \nmid j$, then $k \nmid j w_\ell$ for all $\ell$. So no eigenvalue
$e^{2\pi i j w_\ell/k}$ of $P_{\gamma^j} = P_\gamma^j$ is equal to $1$, and
$\gamma^j$ is nondegenerate.
\end{proof}

In particular, in the pseudofree case the tangent weights of each $\gamma_i$ are units, $w_\ell \in (\mathbb{Z}/k_i\mathbb{Z})^{\times}$.

\begin{example} Following Example \ref{ex:rational_ell}, let $\gamma_s $ be the $s$-th axis, with $k_s \geq 2$, and let $p \in \gamma_s$. For $t\neq s$, the vectors $e_t$ and $i e_t$ are tangent to $\partial E(a)$ at $p$. The standard Liouville form vanishes on $e_t$ and $i e_t$ for $t\neq s$, hence $\xi_p = \bigoplus_{t\neq s}\mathbb{C}e_t$. Moreover, $\varphi^{1/k_s}$ acts on $\mathbb{C}e_t$ by $e^{2 \pi i k_t/k_s}$, so the tangent weights of $\gamma_s$ are
\[\{[k_t] \ | \ t\neq s \} \subset \mathbb{Z}/k_s\mathbb{Z}. \]

For $E(\frac{1}{2},\frac{1}{3}, \frac{1}{5} )$, the weights of $\gamma_3$ are $ \{2,3\} \subset \mathbb{Z}/5\mathbb{Z}  $.

\end{example}

\subsection{The Conley--Zehnder index}

A closed Reeb orbit comes with a path of linear maps, the linearized flow along it. By Lemma \ref{lem:Reeb_splitting}, it restricts to a path of symplectic maps of $\xi$. In this subsection, we recall the Conley--Zehnder index, which assigns to such a path an integer measuring how much the linearized flow rotates the directions transverse to the orbit. This index provides the grading of symplectic homology, and the main theorem of this paper rests on computing it in two different ways.

Let $\mathrm{Sp}(2n)$ denote the group of linear maps of $\mathbb{R}^{2n} = \mathbb{C}^n$ preserving the standard symplectic structure. The set
\[
\mathrm{Sp}^{0}(2n) = \{A \in \mathrm{Sp}(2n) \ | \ \mathrm{det}(A-\mathrm{id}) = 0\}
\]
is a hypersurface (with singularities). Its complement $\mathrm{Sp}^*(2n)$ has exactly two connected components, distinguished by the sign of $ \mathrm{det}(A-\mathrm{id})$. Polar decomposition gives a diffeomorphism $\mathrm{Sp}(2n) \cong \mathrm{U}(n) \times \mathcal{P}$, where $\mathcal{P}$ is the set of symmetric positive definite symplectic matrices. Since $\mathcal{P}$ is contractible, $\mathrm{Sp}(2n)$ deformation retracts onto $\mathrm{U}(n)$. In particular, the inclusion $\mathrm{U}(n) \subset \mathrm{Sp}(2n)$ induces an isomorphism
\[
\pi_1(\mathrm{Sp}(2n))\cong \pi_1(\mathrm{U}(n)) \cong \mathbb{Z},
\]
where the second isomorphism is induced by $\mathrm{det} \colon \mathrm{U}(n) \to S^1$. For a loop $\psi$, the integer corresponding to $\psi$ under this isomorphism is called its \textit{Maslov index} \cite{RS93}, denoted by $\mathrm{Maslov}(\psi)$.

Let $\widetilde{\mathrm{Sp}}(2n)$ denote the universal cover of $\mathrm{Sp}(2n)$, which can be identified with the set of continuous paths $\Phi\colon [0,1] \to \mathrm{Sp}(2n) $ with $\Phi(0) = \mathrm{id}$, modulo homotopies that fix the endpoints. We call $\Phi$ \textit{nondegenerate} if $\Phi(1) \in \mathrm{Sp}^*(2n)$, i.e. $\mathrm{det}(\Phi(1)-\mathrm{id}) \neq 0$. Every path $\Phi$ extends to $[0,\infty)$ by $\Phi(t+1) = \Phi(t)\Phi(1)$, and its $j$-th iterate is $\Phi^j(t) \coloneqq \Phi(jt)$ for $t \in [0,1]$; this agrees with the $j$-th power of $\Phi$ in the group $\widetilde{\mathrm{Sp}}(2n)$.

\begin{theorem}[\cite{CZ84,SZ92,RS93}]\label{thm:CZ_properties}
    For every $n\geq1$, there is a function $\mu$, called the \emph{Conley--Zehnder index}, from the nondegenerate elements of $\widetilde{\mathrm{Sp}}(2n)$ to $\mathbb{Z}$, with the following properties:
    \begin{enumerate}[label=\textbf{CZ\arabic*.}, ref=CZ\arabic*]
        \item (Homotopy) $\mu$ is constant along homotopies of paths $\Phi_s$ starting at $\mathrm{id}$ whose endpoints $\Phi_s(1)$ stay nondegenerate.
        \item (Naturality) $\mu(C \Phi C^{-1}) = \mu(\Phi)$ for $C \in \mathrm{Sp}(2n)$.
        \item (Loop) If $\psi$ is a loop in $\mathrm{Sp}(2n)$ based at $\mathrm{id}$, then $\mu(\psi \Phi)= \mu(\Phi) + 2\mathrm{Maslov}(\psi)$.
        \item (Product) $\mu(\Phi \oplus \Psi) = \mu(\Phi) + \mu (\Psi)$ for nondegenerate $\Phi \in \widetilde{\mathrm{Sp}}(2n_1)$ and $\Psi \in \widetilde{\mathrm{Sp}}(2n_2)$.
        \item (Signature) If $S$ is a nondegenerate symmetric $2n\times 2n$ matrix with $\|S\|<2\pi$, then $\mu(e^{J_0St})= \frac{1}{2}\mathrm{sign}(S)$, where $J_0$ is multiplication by $i$.
    \end{enumerate}
\end{theorem}

For $\lambda \in \mathbb{R}$, we define the rotation $\rho_{\lambda} \in \widetilde{\mathrm{Sp}}(2)$ as the path  \[ \rho_{\lambda}(t) = e^{2\pi i\lambda t} \in \mathrm{U}(1)\subset \mathrm{Sp}(2), \ \text{for } \ t \in [0,1]. \]
The path $\rho_{\lambda}$ is nondegenerate if and only if $\lambda \notin \mathbb{Z}$, and for $l \in \mathbb{Z}$ the path $\rho_l$ is a loop with $\mathrm{Maslov}(\rho_l) = l$.

\begin{corollary}\label{cor:CZ_rotation}
If $\lambda \notin \mathbb{Z}$, then $\mu (\rho_{\lambda}) = 2\lfloor\lambda \rfloor +1$.
\end{corollary}
\begin{proof}
Write $\rho_\lambda = \rho_{\lfloor\lambda\rfloor}\,\rho_{\lambda - \lfloor\lambda\rfloor}$ and apply the loop and signature properties; see e.g.~\cite[(3.1)]{CGG26}.
\end{proof}

For degenerate paths we use the Robbin--Salamon extension $\mathrm{RS}$ of $\mu$ \cite{RS93}, which is defined on all of $\widetilde{\mathrm{Sp}}(2n)$ and takes values in $\frac{1}{2} \mathbb{Z}$.
\begin{definition}[\cite{SZ92,Long02}]\label{def:mean_index}
    The \emph{mean index} of $\Phi \in \widetilde{\mathrm{Sp}}(2n)$ is
    \[ \hat{\mu} (\Phi) = \underset{j \to \infty}{\mathrm{lim}} \mathrm{RS}(\Phi^j)/j. \]
\end{definition}

\begin{proposition}[{\cite{SZ92, Long02}}]\label{prop:mean_index}
    For every $\Phi \in \widetilde{\mathrm{Sp}}(2n) $, the limit above exists.  The map $\hat{\mu} \colon \widetilde{\mathrm{Sp}}(2n) \to \mathbb{R}$ is continuous and satisfies the following properties.
    \begin{enumerate}
        \item $\hat{\mu}$ is conjugation invariant, additive under direct sums, and $\hat{\mu}(\Phi^j)= j\hat{\mu}(\Phi)$ for $j\geq1$.
        \item  $\hat{\mu}(\psi) = 2\mathrm{Maslov}(\psi)$ for any loop $\psi$.
    \end{enumerate}
\end{proposition}

As a consequence, $\hat{\mu}(\rho_{\lambda}) = 2\lambda$. Indeed, for $\lambda \notin \mathbb{Z}$ the limit can be computed along the $j$ with $j\lambda \notin \mathbb{Z}$, where $\mathrm{RS}(\rho_{\lambda}^j) = \mu(\rho_{j\lambda}) = 2\lfloor j\lambda\rfloor +1$, so $\hat{\mu}(\rho_{\lambda}) = \underset{j\to \infty}{\mathrm{lim}}(2\lfloor j\lambda\rfloor +1)/j = 2\lambda$; for $\lambda \in \mathbb{Z}$, $\rho_{\lambda}$ is a loop and $\hat{\mu}(\rho_{\lambda}) = 2\mathrm{Maslov}(\rho_{\lambda}) = 2\lambda$.

To assign a Conley--Zehnder index to a closed Reeb orbit, we need to identify the contact structure along the orbit with $\mathbb{C}^n$.

\begin{convention}\label{conv:trivialization}
    Let $\gamma$ be a closed Reeb orbit of period $T$ through $p$. We trivialize $\xi$ along $\gamma$ by a symplectic trivialization that extends over a capping disk of $\gamma$, as in~\cite[Lemma~2.2]{GRT25}. In this trivialization, the linearized flow $ d_p\varphi^{tT}|_{\xi_p}$, with $t \in [0,1]$, becomes a path in $\mathrm{Sp}(2n)$ starting at $\mathrm{id}$, and we denote its class by $\Phi_\gamma \in \widetilde{\mathrm{Sp}}(2n)$. We set
    \[
    \mathrm{RS}(\gamma) = \mathrm{RS}(\Phi_\gamma), \qquad \hat{\mu}(\gamma) = \hat{\mu}(\Phi_\gamma), \ \text{and} \ \qquad \mu(\gamma) = \mu(\Phi_\gamma) \ \text{if $\gamma$ is nondegenerate.}
    \]
\end{convention}

Two features of this convention are used throughout. First, the indices are well defined. Since $H_2(S^{2n+1}) = 0$, any two such trivializations are homotopic, and changing the trivialization within its homotopy class, or moving the starting point $p$ along $\gamma$, replaces $\Phi_\gamma$ by a conjugate, which leaves all three indices unchanged. Second, the convention is compatible with iteration: capping $\gamma^j$ by the $j$-fold cover of a capping disk of $\gamma$ shows that
\[
\Phi_{\gamma^j} = \Phi_\gamma^j .
\]

%% file: CZ_two_ways.tex
\section{Conley-Zehnder index two different ways}\label{sec:CZ_two}

In this section, we deduce two equivalent expressions for the CZ index of any fixed exceptional orbit $\gamma_i$ (and its iterates). 
The first way of computing the CZ index will be using the filtered symplectic homology barcode following \cite{GRT25}, which depends only on the isotropy orders of the exceptional orbits. 
The second way will be using an explicit trivialization of the contact structure along the exceptional orbit, which depends on the local tangent weights. 

In both computations, we will seek an expression of the CZ index of $\gamma_i^j$ as a sum of a linear ``drift'' term and an oscillatory ``sawtooth'' term. 
This may be roughly thought of as the statement: the index of the $j$th iterate of $\gamma_i$ is equal to $j$ times the mean index of $\gamma_i$, along with an oscillatory correction term (cf. \cite{Long02},\cite{LZ02},\cite{SZ92}). 
This was motivated by considering an exact version of \emph{index recurrence} following \cite[Thm.~3.3]{CGG26} and \cite[Thm.~5.2]{GG20}. 
We show that given such two decompositions, the linear terms and oscillatory terms must individually agree, and equating the oscillatory terms gives the following \emph{sawtooth identity} for each $i$ with $k = k_i$, and any $j \in \mathbb{Z}_{>0}$

\begin{equation*}
     \sum_{\ell = 1}^n \saw{\frac{jw_{\ell}}{k}} = \sum_{i' \neq i}\saw{\frac{jk_{i'}}{k}} + (n+1-m)\saw{\frac{j}{k}}\tag{$\handsaw$}
\end{equation*}
Here, $\saw{\cdot}$ is the odd sawtooth function (Definition \ref{def:odd_sawtooth}) given by 
\[ 
    \saw{x} = x-\lfloor x\rfloor -\frac{1}{2} \text{ for }x\notin \Z, \quad \saw{x}=0 \text{ for }x\in \Z.
\]

\subsection{Index from filtered symplectic homology}
We start by stating the necessary results from \cite{GRT25} for understanding the barcode structure of filtered symplectic homology in the case of a Besse contact sphere. For more detailed background on symplectic homology, we refer the reader to \cite[\S5]{GH18}.

Throughout, $W \subset \mathbb{R}^{2n+2}$ is a star-shaped domain whose boundary $(Y,\alpha) = (\partial W,\lambda_0|_{\partial W})$ is Besse with pseudofree Reeb action. 
All symplectic homology is taken with $\mathbb{F}_2$ coefficients, and we grade as in \cite{GRT25} where a nondegenerate Reeb orbit $x$ contributes generators $\check{x}, \hat{x}$ in degrees $\mu(x)$ and $\mu(x)+1$, and constant orbits are graded so that they compute $H_{*+n+1}(W,\partial W)$.
Note that the results of \cite{GRT25} are for $\mathbb{R}^{2n}$ whereas we work in $\mathbb{R}^{2n+2}$. 

\begin{remark}
    The results of \cite{GRT25} apply to general Besse contact spheres, not just those with pseudofree Reeb action. 
    However, for sake of clarity, we will state results in our specialized case. 
\end{remark}

\begin{lemma}[Lowest action bar]\label{lem:lowest_action}
    For $0<t\leq \on{minSpec}(Y,\alpha)$,
    \[
        SH^t_k(W) \cong \begin{cases}
            \mathbb{F}_2 & \ k=n+1,\\
            0 & \ \text{otherwise}
        \end{cases}
    \]
\end{lemma}
\begin{proof}
    Below the minimum action, only constant orbits contribute to the symplectic homology, so $SH^t_k(W) \cong H_{k+n+1}(W,\partial W)$. 
    Since $W\subset \mathbb{R}^{2n+2}$ is star-shaped, the only nonzero group is $H_{2n+2}(W,\partial W) \cong \mathbb{F}_2$. 
\end{proof}

\begin{theorem}\cite[Prop.~4.1, Cor.~4.2]{GRT25}\label{thm:barcode_rank}
    \begin{enumerate}
        \item For any Besse contact form on $S^{2n+1}$ and every $t > 0,$
              \[
                \on{dim}SH^t_*(W) = 1.
              \]  
        \item If $I_1$ and $I_2$ are bars in the barcode of $SH^t(W)$ and $I_2$ begins at or after the end of $I_1$, then $\deg{I_1}<\deg{I_2}.$
    \end{enumerate}
\end{theorem}

By \cite[Thm.~4]{GRT25}, $Y_T$ is connected for every $T \in \mathrm{Spec}(Y,\alpha)$.
Hence all closed orbits of period $T$ have the same Robbin--Salamon index
\cite[Cor.~2.3]{GRT25}, which we denote by $\mathrm{RS}(Y_T)$.

\begin{lemma}{\cite[Lem.~3.3]{GRT25}}\label{lem:local_homology}
    For any $T \in \mathrm{Spec}(Y,\alpha)$ and small $\epsilon > 0$,
    \begin{equation}\label{eq:local_homology}
        \mathrm{SH}^{[T-\epsilon,T+\epsilon]}_{*+\mathrm{RS}(Y_T)-\frac{1}{2}\mathrm{dim}(S_T)}(W)
        \cong \mathrm{H}_*(Y_T;\mathbb{F}_2).
    \end{equation}
\end{lemma}

By Theorem \ref{thm:barcode_rank}, for each $t>0$ there is a unique nonzero class in $SH^t(W)$; let $b(t)$ denote its degree. 
Since $SH^t$ only changes when $t$ crosses the spectrum, $b$ is constant on each component of $(0,\infty) \setminus \Spec(Y, \alpha)$. 
For $T \in \Spec$, write $b_\pm(T) = b(T\pm \epsilon)$ for the degrees of the incoming and outgoing barcodes. 

\begin{lemma}\label{lemma:barcode_sequence}
    Let $T \in \Spec(Y, \alpha)$.  
    \begin{enumerate}
        \item The map $SH^{T-\epsilon}(W) \xrightarrow{\iota} SH^{T+\epsilon}(W)$ is zero; 
        \item $\on{dim}SH^{[T-\epsilon,T+\epsilon]}(W) = 2$; and 
        \item $SH^{[T-\epsilon,T+\epsilon]}_k(W) \neq 0$ if and only if $k \in \{b_-(T)+1, b_+(T)\}$
    \end{enumerate} 
\end{lemma}

\begin{proof}
    Consider the exact sequence of the action filtration
    \[
        \cdots \to SH^{T-\epsilon}_k \xrightarrow{\iota} SH^{T+\epsilon}_k \to SH^{[T-\epsilon,T+\epsilon]}_k \to SH^{T-\epsilon}_{k-1} \xrightarrow{\iota} \cdots.
    \]
    By Theorem \ref{thm:barcode_rank}, $\iota$ is a map between one-dimensional vector spaces, so it is either zero or an isomorphism. 
    If it were an isomorphism, then $SH^{[T-\epsilon,T+\epsilon]} = 0$, contradicting \eqref{eq:local_homology}. 
    Hence, $\iota = 0$, and we get the short exact sequence 
    \[ 
        0 \to SH^{T+\epsilon}_k \to SH^{[T-\epsilon,T+\epsilon]}_k \to SH^{T-\epsilon}_{k-1} \to 0.
    \]
\end{proof} 

\begin{corollary}[Isotropy orders are coprime]\label{cor:coprimality}
    For $T \in \Spec \setminus \mathbb{Z}$, $Y_T$ is a single orbit. Consequently, the isotropy orders $k_1,\dots, k_m$ are pairwise coprime. 
\end{corollary}
\begin{proof}
    For noninteger action, $Y_T$ is a disjoint union of $r$ circles, so $\on{dim}H_*(Y_T;\mathbb{F}_2) = 2r$. 
    By Lemma \ref{lemma:barcode_sequence} (ii), $2r = 2$. 
    To see that this implies pairwise coprime orders, note that if $d = \gcd{k_i,k_j}>1$ with $i \neq j$, then $\gamma_i^{k_i/d}$ and $\gamma_j^{k_j/d}$ both have period $1/d \notin \mathbb{Z}.$
\end{proof}

\begin{lemma}(cf. \cite[Lem.~3.3]{GRT25})\label{lem:window}
    Let $T \in \Spec(Y,\alpha)$ and $\epsilon >0$ small. 
    \begin{enumerate}
        \item If $T \notin \mathbb{Z}$ and $Y_T = \gamma$, then 
        \[
            SH^{[T-\epsilon,T+\epsilon]}_{\mu(\gamma)}(W) \cong \mathbb{F}_2, \qquad SH^{[T-\epsilon,T+\epsilon]}_{\mu(\gamma)+1}(W) \cong \mathbb{F}_2
        \]
        and all other degrees vanish.
        \item If $T \in \mathbb{Z}$, then
        \[
            SH^{[T-\epsilon,T+\epsilon]}_{\RS(Y_T)-n}(W) \cong \mathbb{F}_2, \qquad SH^{[T-\epsilon,T+\epsilon]}_{\RS(Y_T)+n+1}(W) \cong \mathbb{F}_2
        \]
        and all other degrees vanish. 
    \end{enumerate}
\end{lemma}

\begin{proof}
    By Lemma \ref{lem:local_homology}, the local homology is $H_*(Y_T)$ shifted by $\RS(Y_T) - \frac{1}{2}\dim{S_T}$. 
    In (i), $Y_T = \gamma$ is nondegenerate by Lemma \ref{lem:coprime_weights}, so $\RS = \mu$ and since $S_T$ is a single point, the shift is just $\mu(\gamma)$, and $H_*(S^1)$ is concentrated in degrees $0$ and $1$. In (ii), $Y_T \cong S^{2n+1}$ so the shift is $RS(Y_T) -n$, and $H_*(S^{2n+1})$ is concentrated in degrees $0$ and $2n+1$. 
\end{proof}

Combining the above, we may deduce the following structural property on the barcode jump sizes at each value in the action spectrum. 
\begin{proposition}\label{prop:jump_size}
    Let $T \in \Spec(Y,\alpha)$;
    \begin{enumerate}
        \item If $T \notin \mathbb{Z}$ and $Y_T =\gamma$, then $b_-(T) = \mu(\gamma) - 1$ and $b_+(T) = \mu(\gamma)+1$. 
        \item If $T \in \mathbb{Z}$, then $b_-(T) = \RS(Y_T) - n - 1$ and $b_+(T) = \RS(Y_T)+ n+1$
    \end{enumerate}
\end{proposition}

\begin{proof}
    Comparing Lemma \ref{lemma:barcode_sequence} and Lemma \ref{lem:window}, we see that in the case of (i), $\{b_-(T)+1, b_+(T)\} = \{\mu(\gamma), \mu(\gamma)+1\}$. Since the degrees of bars are increasing in $t$ (Theorem \ref{thm:barcode_rank}(ii)), we get that $b_-(T) +1 = \mu(\gamma)$, and $b_+(T) = \mu(\gamma)+1$. Case (ii) follows by replacing $\{\mu(\gamma),\mu(\gamma)+1\}$ in the above argument by $\{\RS(Y_T) -n,\RS(Y_T)+n+1\}$. 
\end{proof}

For $T>0$, let $Q(T)$ be the number of non-integer spectral values in $(0,T)$, i.e. the number of iterates $\gamma_i^j$ with $k_i \nmid j$ and period less than $T$. 
The following corollary gives an exact formula for the CZ index of an iterate $\gamma_i^j$ by inverting the degree formula, counting how many prior jumps of $2$ and $(2n+2)$ have occurred since the initial bar at degree $n+1$. 

\begin{corollary}[Index formula from symplectic homology]\label{cor:barcode_index_formula}
    For every exceptional orbit $\gamma_i$ and every $j\geq 1$ with $k_i \nmid j$,
    \begin{equation}\label{eq:barcode_index_formula}
        \mu(\gamma_i^j) = n+2+2Q(j/k_i)+(2n+2)\lfloor j/k_i\rfloor
    \end{equation}  
\end{corollary}
\begin{proof}
    By Lemma \ref{lem:lowest_action}, $b = n+1$ below minSpec. By Proposition \ref{prop:jump_size}, $b$ increases by $2$ at each non-integer spectral value, and by $2n+2$ at each integer. By Corollary \ref{cor:coprimality}, the non-integer spectral values are exactly the periods of one orbit (possibly multiply covered), hence $b_-(T) = n+1+2Q(T)+(2n+2)\lfloor T \rfloor$, and Proposition \ref{prop:jump_size} gives $\mu(\gamma_i^j) = b_-(j/k_i)+1$. 
\end{proof}

\begin{figure}[ht]
\centering
\includegraphics[width=.8\linewidth]{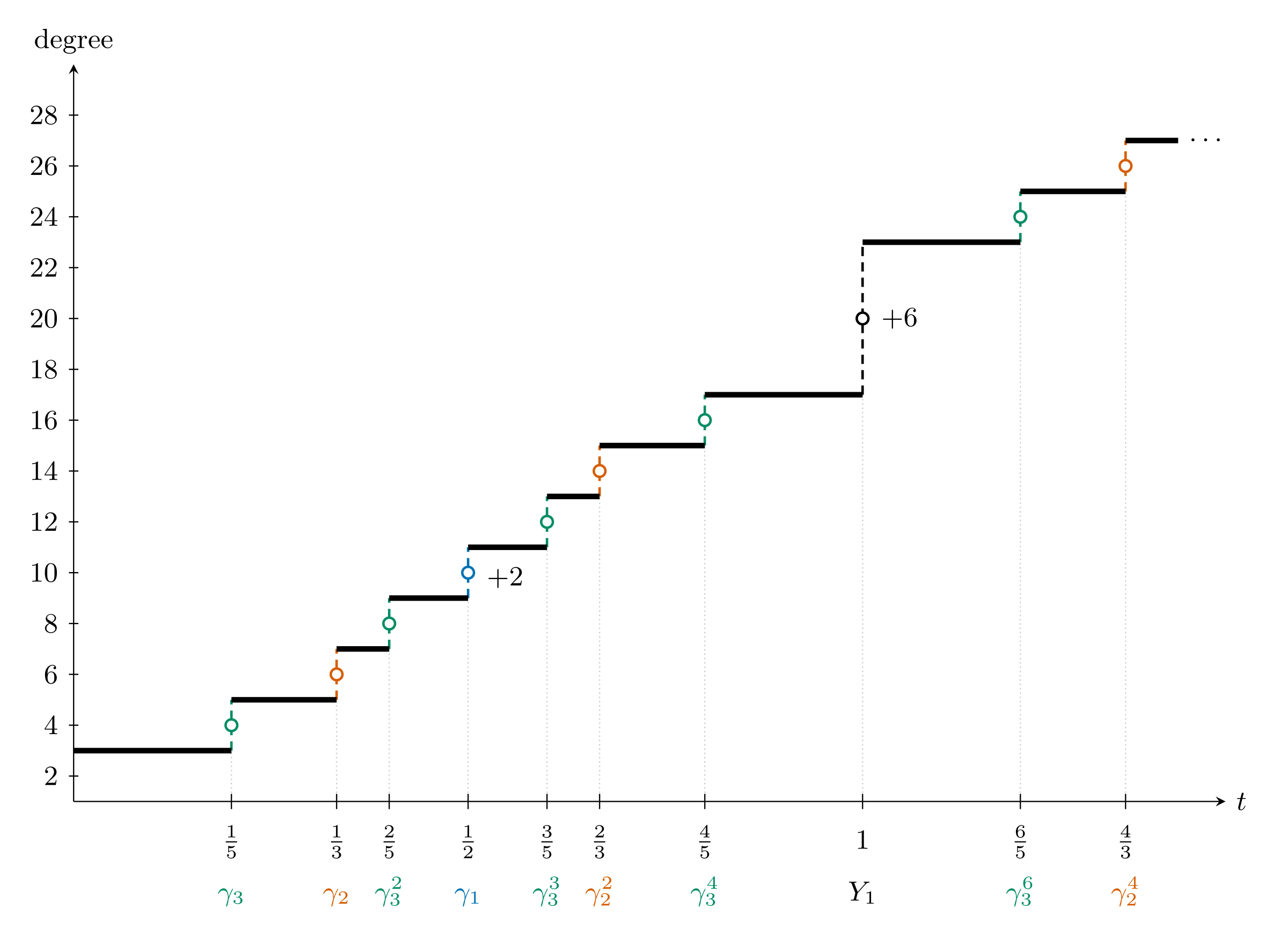}
\caption{The barcode of $SH^t(W)$ for $W=E(\frac12,\frac13,\frac15)$. Here, the colored dots indicate the midpoints of each jump, exactly the CZ index of the orbit at that action level.}
\label{fig:ellipsoid_barcode}
\end{figure}

\begin{example}[Barcode for a rational ellipsoid]
    Let $W = E\left(\frac{1}{2}, \frac{1}{3}, \frac{1}{5}\right)$, with exceptional orbits $\gamma_1,\gamma_2,\gamma_3$ of isotropy order $2,3,5$ as in Example \ref{eg:rational_ellipsoid}.
    Here $n=2$, so the barcode of $SH^t(W)$ begins in degree $3$, and its degree increases by $2$ at each non-integer spectral value and by $6$ at each integer. 
    The barcode is shown in Figure~\ref{fig:ellipsoid_barcode}. 
    For instance, there are six spectral values below $\frac{4}{5}$, so $\mu(\gamma_3^4)=4+2\cdot6=16$.
\end{example}

\begin{remark}
    An interactive barcode visualizer for any $n$ and any set of isotropy orders can be found \href{https://michael-huang2001.github.io/cz-staircase.html}{here}.
\end{remark}

As alluded to at the start of this section, we want a decomposition of \eqref{eq:barcode_index_formula} into a ``drift'' and ``oscillation'' component. 
Here, we make this decomposition precise. 
\begin{definition}\label{def:odd_sawtooth}
    Define the \emph{odd sawtooth function} $\saw{\cdot}$ by
    \[ 
    \saw{x} = \begin{cases} x-\lfloor x\rfloor -\frac{1}{2}& \ \text{ if }x \notin \mathbb{Z},\\
    0& \ \text{ if } x \in \mathbb{Z}
    \end{cases}.
    \]
\end{definition}
Let $N =  n + 1- m +\sum_{i=1}^m k_i.$ 
This turns out to be equal to half of the Robbin-Salamon index of the principal family $Y_1$.

\begin{corollary}\label{cor:barcode_drift_osc}
    For every exceptional orbit $\gamma_i$ and every $j\geq 1$ with $k_i \nmid j$,
    \begin{equation}\label{eq:barcode_drift_osc}
        \mu(\gamma_i^j) = \frac{2N}{k_i}j - 2\left[ \sum_{i'\neq i} \saw{\frac{jk_{i'}}{k_i}}+ (n+1-m)\saw{\frac{j}{k_i}}\right].
    \end{equation}
\end{corollary}
\begin{remark}
    The first term grows linearly in $j$ with slope $2N/k_i$, the ``mean index'' of $\gamma_i$ (we will see later that this term is exactly the mean index, see Remark \ref{rem:mean_index}). The second term is a sum of sawtooth functions, thought of as a correction term coming from the jumps at the other orbits $\gamma_{i'}$, along with a count of jumps coming from passing integer action values. 
\end{remark}

\begin{proof}
    Set $T = j/k_i \notin \mathbb{Z}$. 
    We start by counting $Q(T)$ one exceptional orbit $\gamma_{i'}$ at a time. 
    The iterates of $\gamma_{i'}$ with period less than $T$ are exactly the $\gamma_{i'}^{j'}$ with $j'<Tk_{i'}$, excluding the integer multiples of $k_{i'}$.
    There are exactly $q_{i'}(T) := \lceil k_{i'}T\rceil -1 - \lfloor T\rfloor = \lceil k_{i'}T\rceil -\frac{1}{2}-T+\saw{T}$ of these. 
    \begin{itemize}
        \item When $i = i'$, this becomes \[q_{i}(T) = k_iT- \frac{1}{2}-T+\saw{T}.\]
        \item When $i \neq i'$, using $\lceil x\rceil = x+\frac{1}{2}-\saw{x}$ for $x \notin \mathbb{Z}$ gives \[q_{i'}(T) = k_{i'}T -\saw{k_{i'}T} - T + \saw{T}.\]
    \end{itemize}
    Summing, we get 
    \[ 
        Q(T) = \sum_{i'}q_{i'}(T) = \left( \sum_{i'} k_{i'} -m \right) T + m\saw{T}- \sum_{i'\neq i}\saw{k_{i'}T} - \frac{1}{2}
    \]
    Substituting into \eqref{eq:barcode_index_formula} and collecting terms
    \[
        \mu(\gamma_i^j) = n+2+2\left( \sum_{i'} k_{i'} -m \right) T + 2m\saw{T}- 2\sum_{i'\neq i}\saw{k_{i'}T} - 1+ (2n+2)(T-\frac{1}{2}-\saw{T})
    \]
    \begin{itemize}
        \item Constant terms: $n+2 -1 -(n+1) = 0.$
        \item Coefficient of $T$: $2(\sum_{i'}k_{i'}-m+n+1) = 2N \Rightarrow 2NT = \frac{2N}{k_i}j.$
        \item Coefficient of $\saw{T}$: $-2(n+1-m).$
        \item Remaining terms: $-2\sum_{i'\neq i}\saw{k_{i'}T}.$
    \end{itemize}
    Resubstituting $T = j/k_{i}$ gives exactly \eqref{eq:barcode_drift_osc}. 
\end{proof}

\subsection{Local computation with weights}

We now compute the same index from the tangent weights. The return map of
$\gamma_i$ is a direct sum of rotations by the angles $2\pi w_\ell/k_i$. So, up to
conjugation, its linearized flow is homotopic to a direct sum of rotations
$\rho_{\lambda_\ell}$ with $\lambda_\ell \equiv w_\ell/k_i \bmod \mathbb{Z}$. By
Corollary~\ref{cor:CZ_rotation}, each of them contributes
\[
    2\lfloor j\lambda_\ell\rfloor + 1 = 2j\lambda_\ell - 2\saw{j\lambda_\ell}
\]
to the index of $\gamma_i^j$, which is a linear drift and a sawtooth oscillation.

\begin{lemma}[Index formula from local data]
    Let $\gamma_i$ be an exceptional orbit with tangent weights $(w_1,...,w_n)$. Then, for any $j \geq 1$ with $k_i \nmid j$, 
    \begin{equation}\label{eq:local_index_formula}
        \mu(\gamma_i^j) = j \hat{\mu}(\gamma_i) - 2 \sum_{\ell=1}^n\saw{\frac{jw_{\ell}}{k_i}}
    \end{equation} 
\end{lemma}

\begin{proof}
Choose representatives $w_\ell\in\{0,\dots,k_i-1\}$. By the definition of the
tangent weights, there is $C\in\mathrm{Sp}(2n)$ such that
$C^{-1}\Phi_{\gamma_i}C$ and $\rho_{w_1/k_i}\oplus\dots\oplus\rho_{w_n/k_i}$ have the
same endpoint, so they differ by a loop. Since $\rho_1\oplus\mathrm{id}$ generates
$\pi_1(\mathrm{Sp}(2n))$, there is $a\in\mathbb{Z}$ with
\[
    C^{-1}\Phi_{\gamma_i}C=\rho_{\lambda_1}\oplus\dots\oplus\rho_{\lambda_n},
    \quad \lambda_1=\tfrac{w_1}{k_i}+a,\ \
    \lambda_\ell=\tfrac{w_\ell}{k_i}\ \text{for } \ell\geq 2.
\]
In particular, $\hat{\mu}(\gamma_i)=2\sum_\ell\lambda_\ell$. By
Lemma~\ref{lem:coprime_weights}, $j\lambda_\ell\notin\mathbb{Z}$ for all $\ell$.
Since $\Phi_{\gamma_i^j}=\Phi_{\gamma_i}^j$ and $\rho_\lambda^j=\rho_{j\lambda}$,
naturality, the product property and Corollary~\ref{cor:CZ_rotation} give
\[
    \mu(\gamma_i^j)=\sum_\ell\bigl(2\lfloor j\lambda_\ell\rfloor+1\bigr)
    =\sum_\ell\bigl(2j\lambda_\ell-2\saw{j\lambda_\ell}\bigr).
\]
The sawtooth function has period $1$, so
$\saw{j\lambda_\ell}=\saw{jw_\ell/k_i}$, and the claim follows.
\end{proof}

\subsection{The Sawtooth identity}

We now have all the ingredients to derive the Sawtooth identity \eqref{eq:sawtooth}. 
Equations \eqref{eq:barcode_drift_osc} and \eqref{eq:local_index_formula} give two different representations of $\mu(\gamma_i^j)$, both in the form of a linear term plus an oscillation term. 
We first show that in certain cases, this equality implies that the individual terms must be equal. 

Call $f(x)$ an \emph{oscillation of period $k$} if it is $k$-periodic and odd, so that $f(0) = 0$ and $f(k-j) = -f(j)$. In particular, $[x \mapsto \saw{\frac{x}{r}}]$ is an oscillation of period $r$. 
\begin{lemma}\label{lem:matching}
    Let $k \geq 2$. If $f,g$ are oscillations of period $k$ and $\lambda,\mu \in \mathbb{R}$ are such that 
    \[ 
        j\lambda -f(j) = j\mu -g(j), \qquad \text{ for }j =1,...,k-1,
    \]
    then $\lambda = \mu$ and $f = g.$
\end{lemma}

\begin{proof}
    Write $F(j) = j\lambda - f(j)$ and $G(j) = j\mu - g(j)$. 
    We have 
    \[ k\lambda = F(j)+F(k-j)= G(j) + G(k-j) = k\mu\]
    Hence $\lambda = \mu$ and thus $f =g$. 
\end{proof}
Now, we observe that for each $k_i$ the sawtooth terms in both \eqref{eq:barcode_drift_osc} and \eqref{eq:local_index_formula} are oscillations of period $k_i$.
Note that it is generally not true that $k_i$ is the minimal period of these oscillations, but they are $k_i$-periodic nonetheless. 
In particular, this allows us to equate the linear and oscillation terms individually.
\begin{corollary}[Sawtooth identity]
    For $i\in \{1,...,m\}$ with $k=k_i$,
    \begin{equation}\label{eq:sawtooth} 
        \sum_{\ell = 1}^n \saw{\frac{jw_\ell}{k}} = \sum_{i' \neq i}\saw{\frac{jk_{i'}}{k}} + (n+1-m)\saw{\frac{j}{k}} \tag{$\handsaw$}
    \end{equation}
    for all $j\in \mathbb{Z}$. 
\end{corollary}

\begin{remark}\label{rem:mean_index}
    Equating the linear terms also gives that $\hat{\mu}(\gamma_i)=2N/k_i$.
\end{remark}

%% file: weight_matching.tex
\section{Weight matching condition}\label{sec:weight_matching}
In this section, we exhibit a correspondence between the tangent weights of an exceptional orbit and the data of the isotropy orders after ``cancellation''. 
This correspondence forces a certain structural rigidity on the isotropy orders, which we call the \emph{weight matching condition} \eqref{eq:weight_matching}. 

The basic idea is as follows. 
Starting from the sawtooth identity \eqref{eq:sawtooth}, we can take a discrete Fourier transform of both sides over $\mathbb{Z}/k$. 
The frequency-$1$ Fourier coefficient will be a certain $\cot(\pi a/k)$ with $a$ depending on the tangent weight or isotropy order. 
By a classical theorem of Chowla and Okada (\cite{Cho70,Oka77}), the cotangents $\cot(\pi a/k)$ admit no rational linear relations other than the obvious ones $\cot(\pi (-a/k))= -\cot(\pi a/k)$, and hence the $n$ rigid values coming from the tangent weights force the $m$ isotropy orders to obey a structural cancellation property. 

\subsection{Discrete Fourier transforms and Chowla--Okada}

Let $s_a: \mathbb{Z}/k \to \mathbb{R}$ denote the function $s_a(j) = \saw{ja/k}$. It is well defined since $\saw{\cdot}$ has period $1$, and let $\hat{s}_a(\ell)$ be the frequency-$\ell$ discrete Fourier coefficient of $s_a$ over $\mathbb{Z}/k$, given by 
\[
    \hat{s}_a(\ell) = \sum_{j \in \mathbb{Z}/k}s_a(j)e^{-2\pi i j \ell/k}.
\]
\begin{lemma}[Fourier coefficient]\label{lem:fourier_coefficient}
    Fix some $k \geq 2$ and $a \in (\mathbb{Z}/k)^\times$. Then $s_a(j)$ has frequency-$1$ Fourier coefficient 
    \[
        \hat{s}_a(1) = \sum_{j \in \mathbb{Z/k}} \saw{\frac{ja}{k}}e^{-2\pi i j/k} = \frac{i}{2}\cot \frac{\pi \bar{a}}{k}, \qquad \text{where } a\bar{a} = 1. 
    \]
\end{lemma}
\begin{proof}
    We start with two observations for a primitive $k$th root of unity $\zeta_k$:
    \[ \sum_{j=0}^{k-1}\zeta_{k}^j= 0 \quad \text{ and }\quad  \sum_{j=0}^{k-1} j\zeta_k^j = \frac{k}{\zeta_k-1}.\]
    Since $a$ is invertible in $\mathbb{Z}/k$, we reindex $j \mapsto j\bar{a}$ and the Fourier coefficient becomes 
    \[ \sum_{j=0}^{k-1} \saw{\frac{j}{k}}\zeta_k^j \] for the primitive $k$th root of unity $\zeta_k = e^{-2\pi i\bar{a}/k}$. 
    Now $j \leq k-1$ so $\lfloor j/k\rfloor = 0$ and the sawtooth simplifies to $\saw{\frac{j}{k}} = \frac{j}{k}-\frac{1}{2}$ when $j \neq 0$, and $\saw{0} =0$. 
    Expanding, we get 
    \[
        \sum_{j=0}^{k-1} \left(\frac{j}{k} - \frac{1}{2}\right)\zeta_k^j + \frac{1}{2}= \frac{1}{\zeta_k-1}+\frac{1}{2} = \frac{\zeta_k+1}{2(\zeta_k-1)}
    \]
    For $\zeta = e^{i\theta}$, we have 
    \[ 
        \frac{\zeta+1}{\zeta-1} = \frac{e^{i\theta/2}+e^{-i\theta/2}}{e^{i\theta/2}-e^{-i\theta/2}} = -i\cot(\theta/2).
    \]
    In our case, $\theta_k = -2\pi\bar{a}/k$ and the extra factor of $1/2$ gives 
    \[
        \hat{s}_a(1) = \frac{i}{2}\cot \frac{\pi \bar{a}}{k}.
    \]
\end{proof}

The second input for this section is the following result.
\begin{theorem}[Chowla \cite{Cho70}, Okada \cite{Oka77, Oka81}]\label{thm:chowla-okada}
    Let $k \geq 3$ and let $A \subset (\mathbb{Z}/k)^\times$ contain exactly one representative of each pair $\{a,-a\}$. Then the numbers $\cot(\pi a/k)$, $a \in A$, are linearly independent over $\mathbb{Q}$. 
\end{theorem}

\subsection{Weight matching condition from the sawtooth identity}

Fix an exceptional orbit $\gamma_i$ with isotropy order $k = k_i$ and let $w_1,...,w_n \in (\mathbb{Z}/k)^\times$ denote its tangent weights. 
Recall the sawtooth identity \eqref{eq:sawtooth}. 
\begin{equation*}
        \sum_{\ell = 1}^n \saw{\frac{jw_\ell}{k}} = \sum_{i' \neq i}\saw{\frac{jk_{i'}}{k}} + (n+1-m)\saw{\frac{j}{k}}.
\end{equation*}
By Corollary \ref{cor:coprimality} and Lemma \ref{lem:coprime_weights}, each $k_{i'}$ with $i'\neq i$ and $w_\ell$ is coprime to $k$, so in particular, they are invertible in $\mathbb{Z}/k$. 
Hence, applying Lemma \ref{lem:fourier_coefficient}, we may extract the frequency-$1$ Fourier coefficient of both sides to get 
\begin{equation}\label{eq:sawtooth_fourier}
    \sum_{\ell = 1}^n \cot \frac{\pi\bar w_\ell}{k} = \sum_{i' \neq i} \cot \frac{\pi \bar{k_{i'}}}{k} + (n+1-m)\cot \frac{\pi}{k},
\end{equation}
where we have divided out the common coefficient of $\frac{i}{2}.$

\begin{definition}\label{def:multiset}
    Fix $i$ with $k = k_i$. Define two multisets in $(\mathbb{Z}/k)^\times$:
    \begin{itemize}
        \item $\mathcal{W}_i = \{w_1,...,w_n\}$, the tangent weights at $\gamma_i$.
        \item $\mathcal{R}_i = \{k_{i'} \text{ mod } k: i' \neq i\} \sqcup \{n+1-m \text{ copies of }1\}$
    \end{itemize}
    Here, it is understood that if $n+1-m <0$, then $\mathcal{R}_i$ contains $m-n-1$ copies of $-1$.
    These are thought of as the multisets of cotangent arguments on the left and right side of \eqref{eq:sawtooth_fourier}.
\end{definition}

\begin{definition}
    Let $X \subset (\mathbb{Z}/k)^\times$ be a multiset. 
    Define $\on{Red}_k(X)$ to be the sub-multiset of $X$ obtained from repeatedly deleting \emph{cancelling pairs} $\{x,k-x\}$ that occur in $X$ (in the case $k = 2$, this is deleting $\{1,1\}$). 
    Note that deleting pairs from $X$ does not change the parity of its cardinality.
    In particular, $|\on{Red}_k(X)| \equiv |X| \mod2$. 
    
\end{definition}

\begin{proposition}[Weight matching condition]\label{prop:weight_matching}
    Let $\gamma_i$ be an exceptional orbit with isotropy order $k = k_i$ and define $\mathcal{W}_i, \mathcal{R}_i$ as in Definition \ref{def:multiset}. Then,
    \begin{equation}\label{eq:weight_matching}
        \on{Red}_k(\mathcal{W}_i) = \on{Red}_k(\mathcal{R}_i). \tag{M}
    \end{equation}
    In particular, $|\on{Red}_k(\mathcal{R}_i)|\leq n$. 
\end{proposition}

\begin{proof}
    If $k = 2$, $(\mathbb{Z}/2)^\times = \{1\}$ with $-1 = 1$, so the condition \eqref{eq:weight_matching} reduces to saying $|\mathcal{W}_i| \equiv |\mathcal{R}_i| \mod2$ which holds by the observation that 
    \[
    |\mathcal{W}_i| = n, \qquad |\mathcal{R}_i|=  (m-1)+|n+1-m| \equiv n \mod2.
    \]
    
    Hence, we can assume $k \geq 3$, so that $b \not\equiv -b$ mod $k$. 
    Moreover, note that the map $\{x,-x\} \mapsto \{\bar{x},-\bar{x}\}$ is well defined and a bijection on the set of classes $\{x,-x\} \subset (\mathbb{Z}/k)^\times$ and reduction commutes with inversion (i.e. $\overline{\on{Red}(X)} = \on{Red}(\bar{X})$), so it is enough to prove $\on{Red}_k(\bar{\mathcal{W}}_i) = \on{Red}_k(\bar{\mathcal{R}}_i)$. 
    By construction, $\bar{\mathcal{W}}_i$ is the multiset of cotangent arguments on the left hand side of \eqref{eq:sawtooth_fourier}, and $\bar{\mathcal{R}}_i$ is the multiset of cotangent arguments on the right.

    Using the fact that $\cot$ is an odd function, write each term of \eqref{eq:sawtooth_fourier} as $\pm \cot \frac{\pi c}{k}$ for $c \in A$, where $A\subset (\mathbb{Z}/k)^\times$ contains exactly one representative of each pair $\{a,-a\}.$ 
    Collecting terms in \eqref{eq:sawtooth_fourier}, we get
    \[ 
        \sum_{c \in A}\left(\delta_{\bar{\mathcal{W}_i}}(c) - \delta_{\bar{\mathcal{R}_i}}(c)\right) \cot \frac{\pi c}{k} = 0. 
    \]
    Here $\delta_X(c) = \#_X(c) - \#_X(-c)$ counts the number of times $c$ appears in $X$ after cancelling all pairs $\{c,-c\}$, i.e. the number of times $c$ appears in $\on{Red}(X)$. 
    By Theorem \ref{thm:chowla-okada} every coefficient must vanish, so we get that $\delta_{\bar{\mathcal{W}_i}}(c) = \delta_{\bar{\mathcal{R}_i}}(c)$ for each $c \in A$. 
    Since $\delta_X(-c) = -\delta_X(c)$, we actually have equality for all $c \in (\mathbb{Z}/k)^\times$. 
    Hence $\on{Red}_k(\bar{\mathcal{W}}_i) = \on{Red}_k(\bar{\mathcal{R}}_i)$. 

    Since there are exactly $n$ tangent weights, we get $|\on{Red}_k(\mathcal{R}_i)| = |\on{Red}_k(\mathcal{W}_i)| \leq |\mathcal{W}_i| = n$.
\end{proof}

%% file: counting_at_ind.tex
\section{Proofs of main theorems} \label{sec:counting}

In this section, we use Condition \eqref{eq:weight_matching} on various exceptional orbits to deduce facts about the number and value of isotropy orders. 
First, by considering the two exceptional orbits with highest isotropy order, we prove Theorem \ref{thm:main_result}. 
Next, we describe an algorithm which produces all \emph{anomalous configurations}, that is, sets of $n+2$ formal isotropy orders which do not violate \eqref{eq:weight_matching}. 
In particular, we show that there are only three possible anomalous configurations on $S^5$. 
Finally, we impose a topological constraint to rule out these anomalous configurations, proving Theorem \ref{thm:contact_MY}. 

Throughout, assume that $W\subset \R^{2n+2}$ is a star-shaped domain whose boundary $(Y,\alpha)=(\partial W, \lambda_0|_{\partial W})$ is Besse with pseudofree Reeb action. Denote \[
    m:=\# \{\textup{exceptional Reeb orbits}\}.\]

\subsection{Weight matching at the top two indices} \label{subsec:top_two}
Here we prove Theorem \ref{thm:main_result}, which we restate for completeness. 

\begin{theorem}[Theorem \ref{thm:main_result}]
    Let $\alpha$ be a Besse contact form on the standard contact sphere $(S^{2n+1},\xi_{\on{std}})$ with pseudofree Reeb flow. 
    Then it has at most $n+2$ exceptional Reeb orbits. 
\end{theorem}

\begin{proof}
    By Corollary \ref{cor:coprimality}, the orders $k_1,...,k_m\geq 2$ are pairwise coprime. 
    In particular, they are pairwise non-equal and we may order them as $1<k_1<\dots<k_m$ without loss of generality.
    Let $k = k_m$ be the largest isotropy order, so that each $k_i$ with $i \neq m$ is its own residue mod $k$.
    Moreover, we may assume $m \geq n+1$ so that the second component of $\mathcal{R}_m$ consists of $m-n-1$ copies of $-1$. 
    We split into cases based on the parity of $k$.
    
    \textbf{Case 1: $k$ is odd}. 
    In this case, condition \eqref{eq:weight_matching} at $\gamma_m$ gives 
    \[ 
    |\on{Red}_k(\{k_1,...,k_{m-1} \} \sqcup \{m-n-1\text{ copies of }-1\})| \leq n.\]
    Note that reduction cannot remove copies of $-1$ in this case, since this would require some $k_i= 1$ which is absurd. 
    Hence we get 
    \[
        |\on{Red}_k(\{k_1,...,k_{m-1}\})| \leq2n-m+1.
    \]
    If $k$ is odd, then each cancelling pair $\{a,k-a\}$ must contain an even integer. 
    Since all isotropy orders are coprime, this means that there can be at most one cancelling pair $\{k_i,k-k_i\} \subset \{k_1,...,k_{m-1}\}$. 
    Hence, 
    \[ 
        |\on{Red}_k(\{k_1,...,k_{m-1}\})| \geq m-1 -2.
    \]
    Thus 
    \[ 
        2n-m+1 \geq m-3 \qquad \text{so}\qquad  m \leq n+2.
    \]

    \textbf{Case 2: $k$ is even}. 
    If $k$ is even, then by coprimality, each $k_i$ with $i \neq m$ must be odd. 
    Let $\ell = k_{m-1}$ be the second highest isotropy order. 
    Again, each $k_i$ with $i <m-1$ is its own residue mod $\ell$, so condition \eqref{eq:weight_matching} at $\gamma_{m-1}$ gives 
    \[ 
        |\on{Red}_\ell(\{k_1,...,k_{m-2} \} \sqcup\{k\on{ mod }\ell\}\sqcup \{m-n-1\text{ copies of }-1\})| \leq n.
    \]
    Since $k$ can cancel with at most one element, we have a coarser bound
    \[
        |\on{Red}_\ell(\{k_1,...,k_{m-2} \} \sqcup \{m-n-1\text{ copies of }-1\})| \leq n+1.
    \]
    As above, reduction cannot remove copies of $-1$, so we have 
    \[
        |\on{Red}_\ell(\{k_1,...,k_{m-2}\})| \leq 2n-m+2.
    \]
    Moreover, since each $k_1,...,k_{m-2},\ell$ is odd, each $\ell - k_i$ is even, so no cancelling pairs $\{k_i, \ell - k_i\}$ may appear in $\{k_1,...,k_{m-2}\}$. 
    Hence 
    \[
        |\on{Red}_\ell(\{k_1,...,k_{m-2}\})| \geq m-2.
    \]
    Combining, we get 
    \[  
        2n-m+2 \geq m-2 \qquad \text{ so }\qquad m\leq n+2.
    \]
    
\end{proof}

\subsection{Anomalous configurations}\label{subsec:anomalous configurations}
Theorem \ref{thm:main_result} allows for one more exceptional orbit than an ellipsoid has, so in this subsection we ask which isotropy orders could occur in the extremal case $m = n+2$. 
We describe an algorithm which produces all of them, as far as Condition \eqref{eq:weight_matching} can see. 

The idea is roughly as follows. 
The set of all possible isotropy orders is given by a hyperplane in the lattice $\mathbb{Z}^{m+1}$. 
Condition \eqref{eq:weight_matching} at each isotropy order says that the tuple lies on one of a family of hyperplanes. 
After application at each of the $m$ isotropy orders, we are generically left with a $0$-dimensional subset of the lattice. 
\begin{definition}
    Fix $n \geq 1$. 
    A \emph{formal configuration} in dimension $2n+1$ is a tuple $(k_1,...,k_m)$, $m \geq 1$, of pairwise coprime integers with $2\leq k_1 <...<k_m$, with the following property. 
    For every $i$ there is a multiset $\mathcal{W}_i \subset (\mathbb{Z}/k_i\mathbb{Z})^\times$ of $n$ elements with 
    \[ 
        \on{Red}_{k_i}(\mathcal{W}_i) = \on{Red}_{k_i}(\mathcal{R}_i)
    \]
    where 
    \[\mathcal{R}_i = \{k_{i'} \text{ mod } k_i: i' \neq i\} \sqcup \{n+1-m \text{ copies of }1\}.
    \]
    We call $k_i$ the \emph{formal isotropy orders}, and we call $\mathcal{W}_i$ a choice of \emph{formal tangent weights} at $k_i$.
\end{definition}
 In particular, a formal configuration is a list of integers that does not violate \eqref{eq:weight_matching} and nothing more. 
 We say it is \emph{realized} if the $k_i$ are isotropy orders of the exceptional orbits of a Besse contact form on $(S^{2n+1}, \xi_{\on{std}})$ with pseudofree Reeb flow. 
 By Corollary \ref{cor:coprimality} and Proposition \ref{prop:weight_matching}, the isotropy orders of such a contact form always give a formal configuration, and its tangent weights are formal tangent weights. 
 We do not claim the converse, in particular, finding a formal configuration does not mean there exists a contact form which realizes it.

 \begin{remark}
     This point of view is inspired by the \emph{formal pseudo-rotations} of \cite[Def. 3.1]{CGG26b}. 
     These are finite collections of elements of $\widetilde{Sp}(2n)$ that satisfy the index constraints imposed by a Reeb pseudo-rotation, but need not come from one. 
 \end{remark}

 \begin{lemma}\label{lem:formal_configurations}
     Let $2\leq k_1<...<k_m$ be pairwise coprime. 
     \begin{enumerate}
         \item $(k_1,...,k_m)$ is a formal configuration if and only if $|\on{Red}_{k_i}(\mathcal{R}_i)|\leq n$ for every $i$. 
         \item If $m \leq n+1$, then $(k_1,...,k_m)$ is a formal configuration, and it is realized by a rational ellipsoid. 
         \item If $m \geq n+3$, then $(k_1,...,k_m)$ is not a formal configuration. 
     \end{enumerate}
 \end{lemma}

\begin{proof}
    (i) If $(k_1,...,k_m)$ is a formal configuration, then $|\on{Red}_{k_i}(\mathcal{R}_i)|= |\on{Red}_{k_i}(\mathcal{W}_i)|\leq n$. 
    Conversely, if $|\on{Red}_{k_i}(\mathcal{R}_i)|\leq n$, then we can add cancelling pairs $\{u,-u\}$ to $\on{Red}_{k_i}(\mathcal{R}_i)$ until it has $n$ elements, giving a set of formal tangent weights at $k_i$.

    (ii) In this case, the rational ellipsoid $E\left(\frac{1}{k_1},...,\frac{1}{k_m}, 1,...,1\right)$ realizes the formal configuration. 

    (iii) The proof of Theorem \ref{thm:main_result} carries over directly here, since we only use formal numerical properties of the isotropy orders. 
\end{proof} 

In particular, only the case $m = n+2$ is left. 
\begin{definition}\label{def:anomalous_configuration}
    A formal configuration in dimension $2n+1$ is \emph{anomalous} if $m = n+2$. 
    We also call it an \emph{anomalous configuration}. 
\end{definition}

If no anomalous configuration in dimension $2n+1$ is realized, then a Besse contact form on $(S^{2n+1}, \xi_{\on{std}})$ with pseudofree Reeb action has at most $n+1$ exceptional orbits. 
From now on, we set $m = n+2$, so that $\mathcal{R}_{i} = \{k_{i'} \text{ mod } k_i : i'\neq i\} \sqcup \{-1\}$ has $n +2 $ elements. 

To describe the algorithm, we need a finer version of the bounds used in the proof of Theorem \ref{thm:main_result}. 
We start by introducing some notation. 
\begin{definition}\label{def:multiplier}
    Let $2\leq k_1<...<k_m$ be pairwise coprime, and set $k_0 = -1$ so that $\mathcal{R}_i$ consists of the $k_i$-residues of the $k_a$ with $a \neq i$. 
    Given a cancelling pair $\{k_a,k_b\} \subset \mathcal{R}_i$ (so that $k_a + k_b \equiv 0 \mod k_i$), its \emph{multiplier} is the integer $c$ in 
    \begin{equation}\label{eq:multiplier}
        k_a + k_b = ck_i.
    \end{equation}
    At most one of the $k_a,k_b$ is $-1$, and the other is at least $2$, so $c \geq 1$. 
\end{definition}

\begin{lemma}\label{lem:cancelling_pairs}
    Let $2 \leq k_1<...<k_m$ be pairwise coprime with $m = n+2$. 
    Then $(k_1,...,k_m)$ is an anomalous configuration if and only if there is a cancelling pair at every $k_i$.
\end{lemma}

\begin{proof}
    We have $|\mathcal{R}_i| = n+2$, and each deleted pair removes two elements.
    So $|\on{Red}_{k_i}(\mathcal{R}_i)| \leq n$ if and only if there is a cancelling pair at $k_i$, and the claim follows from Lemma \ref{lem:formal_configurations} (i).
\end{proof}

We are finally ready to describe the algorithm. 
The basic idea is to eliminate the formal isotropy orders from the highest order down. 
A cancelling pair at $k_m$ expresses $k_m$ in terms of the smaller orders, and substituting back into \eqref{eq:multiplier} at $k_{m-1}$ gives a linear equation in the remaining orders, and so on down to $k_1$. 
After $m$ steps, we can express $k_1$ as a multiple of $k_0 = -1$, and back-substituting gives the other $k_i$ as $i$ increases. 
At this point, if we reach a contradiction such as $k_1= 0$ or a violation of coprimality, the tuple $(k_1,...,k_m)$ is ruled out as an anomalous configuration.
At each step we have a choice of canceling pair and multiplier, so we organize these choices on a lattice. 

Geometrically, the tuple $(k_0,k_1,...,k_m)$ is a point of $\mathbb{Z}^{m+1}$ in the hyperplane $\{x_0 = -1\}$.
A choice of cancelling pair $\{k_a,k_b\}$ and a multiplier $c$ at $k_i$ says that this point also lies on the hyperplane $\{x_a+x_b=cx_i\}$, which passes through the origin. 
After making a choice at each of the $k_i$, we generically get $m$ independent hyperplanes, which intersect in a line through the origin. 
This line meets $\{x_0=-1\}$ in at most a single point, so the choices determine a candidate anomalous configuration. 

At each $k_i$, there are finitely many cancelling pairs to choose from, but a priori infinitely many multipliers. 
This is where it helps to start from the highest order and work down. 
When we get to $k_i$, we have already used the equations at $k_{i+1},...,k_m$ to eliminate the higher orders, so $k_a$ and $k_b$ can be written as a $\mathbb{Q}$-linear combination of isotropy orders up to $k_i$
\[ 
    k_a+k_b= \beta_0k_0 +... + \beta_ik_i.
\]
The following lemma shows that $k_a+k_b$ cannot be an arbitrarily large multiple of $k_i$, so that $c$ is always bounded. 

\begin{lemma}\label{lem:multiplier_bound}
    Let $\{k_a,k_b\}$ be a cancelling pair at $k_i$ with multiplier $c$, and suppose $k_a + k_b= \beta_0k_0 + ...+\beta_ik_i$ with $\beta_j \in \mathbb{Q}$. 
    Then $c \leq |\beta_0| + ... + |\beta_i|$. 
\end{lemma}
\begin{proof}
    Since $|k_j|\leq k_i$ for each $0\leq j \leq i$, we have 
    \begin{equation}\label{eq:multiplier_bound}
         ck_i = \beta_0k_0 + ... + \beta_ik_i \leq (|\beta_0| + ... +|\beta_i|)k_i.
    \end{equation}
        
\end{proof}

The algorithm now proceeds from $i = m$ down to $i = 1$, where at each $k_i$ we do the following for every pair $\{k_a,k_b\}$ with $a,b \neq i$. 
\begin{enumerate}[label=\textbf{Step \arabic*.},leftmargin=*,align=left]
    \item \textbf{Substitute.} Use the equations from the higher orders to write $k_a+k_b = \beta_0k_0+...+\beta_ik_i$.
    \item \textbf{Choose a multiplier.} For each of the finitely many integers $c$ in \eqref{eq:multiplier_bound}, solve $k_a+k_b = ck_i$ for $k_i$ in terms of $k_0,...,k_{i-1}$, and continue with $k_{i-1}$.
\end{enumerate}

Upon reaching $i=1$, we have $k_1$ as a multiple of $k_0 = -1$, and back-substituting gives $k_1,...,k_m$.
We discard the candidate configurations unless $k_1,...,k_m$ are pairwise coprime integers with $2\leq k_1<...<k_m$, and we may also stop earlier if the equations already contradict this. 

An issue, however, arises if it happens that the coefficient $\beta_i$ is equal to the multiplier $c$, so that $k_i$ completely drops out of the equation $k_a+k_b=ck_i$. 
In this case, the hyperplanes are not in general position, and we do not get an expression for $k_i$. 
Instead, we solve the equation for the highest order that is left, and keep $k_i$ as a free variable. 
Down the road, if a sum $k_a+k_b$ still involves a free variable higher than $k_i$, then Lemma \ref{lem:multiplier_bound} does not apply, and we simply keep the congruence $k_i \mid k_a+k_b$. 
So in general, the result of a sequence of choices gives a system of linear equations and congruences, with finitely many systems in total, and anomalous configurations are precisely the solutions of some of them. So we have the following proposition. For the pseudocode of the above algorithm, see Appendix \ref{sec:computations}.

\begin{proposition}\label{prop:algorithm}
    For every $n\geq 1$, the algorithm described above produces finitely many systems of linear equations and congruences in $k_1,...,k_m$.
    The anomalous configurations in dimension $2n+1$ are exactly the solutions of these systems where the $k_i$ are pairwise coprime and satisfy $2\leq k_1<...<k_m$. 
\end{proposition}

For $n = 1$ and $n = 2$, the algorithm is short enough to carry out by hand. 
We first state a useful lemma. 

\begin{lemma}\label{lem:non_cancelling}
    Let $2 \leq k_1<...<k_m$ be pairwise coprime.
    \begin{enumerate}
        \item If $k_b \equiv k_a$ mod $k_i$ for some $1 \leq a < i$, then $\{k_0,k_b\}$ is not a cancelling pair at $k_i$. In particular, $\{k_0,k_a\}$ is not a cancelling pair at $k_i$ for $1\leq a<i$.
        \item If $k_i \geq 3$ and $k_a \equiv k_b$ mod $k_i$, then $\{k_a,k_b\}$ is not a cancelling pair at $k_i$.
    \end{enumerate}
\end{lemma}

\begin{proof}
    (i) We have $k_b  + k_0\equiv k_a - 1$ mod $k_i$, but $k_a-1<k_i$ so this cannot be a cancelling pair. 

    (ii) If $k_a+k_b\equiv 0$ mod $k_i$, then $2k_a\equiv 0 \mod k_i$, so $k_i\mid 2k_a$. By coprimality, this would imply $k_i\mid 2$, a contradiction. 
\end{proof}

When $n =1$, we recover the contact analogue of Seifert's theorem \cite{Sei33}.
\begin{proposition}\label{prop:anomalous_dim_3}
    There are no anomalous configurations in dimension $3$.
    In particular, a Besse contact form on $(S^3,\xi_{\on{std}})$ with pseudofree Reeb flow has at most two exceptional orbits.
\end{proposition}

\begin{proof}
    Suppose $(k_1,k_2,k_3)$ is an anomalous configuration.
    The cancelling pair at $k_3$ must be $k_1 +k_2 = k_3$, so $\mathcal{R}_2 = \{-1,k_1,k_1\}$.
    Since $k_2\geq 3$, no two of these cancel by Lemma \ref{lem:non_cancelling}, a contradiction.
\end{proof}

When $n = 2$, we can list the anomalous configurations on $S^5$. 

\begin{proposition}\label{prop:anomalous_dim_5}
    There are exactly three anomalous configurations in dimension $5$, namely
    \[
        (2,3,5,7), \qquad (3,4,5,7), \qquad (3,5,7,8).
    \]
\end{proposition}

\begin{proof}
    First we show these configurations do indeed satisfy Condition \eqref{eq:weight_matching}. 
    Each of the three tuples is pairwise coprime, so by Lemma \ref{lem:cancelling_pairs} it is enough to give a cancelling pair at every $k_i$:
    \[
    \renewcommand{\arraystretch}{1.2}
    \begin{array}{c|cccc}
         & k_4 & k_3 & k_2 & k_1\\\hline
        (2,3,5,7) & 2+5=7 & 2+3=5 & -1+7=2\cdot 3 & -1+3=1\cdot 2\\
        (3,4,5,7) & 3+4=7 & 3+7=2\cdot 5 & 5+7=3\cdot 4 & 4+5=3\cdot 3\\
        (3,5,7,8) & 3+5=8 & -1+8=7 & 3+7=2\cdot 5 & 7+8=5\cdot 3
    \end{array}
    \]

    Conversely, let $(k_1,k_2,k_3,k_4)$ be an anomalous configuration.
    The cancelling pair at $k_4$ consists of two of $k_1,k_2,k_3$.
    Since $k_4$ is the largest isotropy order, the multiplier in this case must be $c =1$, so we split into three cases.
    
    \textbf{Case 1: $k_4 = k_2+k_3$.}
    Then $\mathcal{R}_3 = \{-1,k_1,k_2,k_2\}$, and by Lemma \ref{lem:non_cancelling} only $k_1$ and $k_2$ can cancel.
    Since $0<k_1+k_2<2k_3$, the multiplier is $1$ and we have $k_1 +k_2 = k_3$.
    Plugging in, we get $k_4 = k_1+2k_2$, so $\mathcal{R}_2 = \{-1,k_1,k_1,k_1\}$, which contains no cancelling pair, a contradiction.

    \textbf{Case 2: $k_4 = k_1+k_3$.}
    Then $\mathcal{R}_3 = \{-1,k_1,k_2,k_1\}$, and as before, $k_3 = k_1+k_2$.
    Plugging in, $k_4 = 2k_1+k_2$, so $\mathcal{R}_2 = \{-1,k_1,k_1,2k_1\}$.
    There are two possible cancelling pairs at this stage.
    \begin{itemize}
        \item If $\{-1,2k_1\}$ is the cancelling pair, then $k_2 = 2k_1-1$, since $2k_1-1<2k_2$.
        \item If $\{k_1,2k_1\}$ is the cancelling pair, then $3k_1 = ck_2$ where $c=2$ since $c=1$ would imply $k_1 \mid k_2$.
        By coprimality, we must then have $k_1 = 2, k_2=3$. 
        In particular, $k_2 = 2k_1-1$. 
    \end{itemize}
    So in terms of $k_1$, the tuple is $(k_1,2k_1-1,3k_1-1,4k_1-1)$ and $\mathcal{R}_1 = \{-1,-1,-1,-1\}$.
    Hence we must have $2 = ck_1$. Since $c \geq 1,$ we have $k_1 = 2$. Back-substituting gives the anomalous configuration $\boxed{(2,3,5,7)}$.

    \textbf{Case 3: $k_4 = k_1+k_2$.}
    Then $\mathcal{R}_3 = \{-1,k_1,k_2,k_1+k_2\}$.
    The pairs $\{k_0,k_1\}$ and $\{k_0,k_2\}$ do not cancel by Lemma \ref{lem:non_cancelling}, and $\{k_1,k_2\}$ cannot cancel since $k_3<k_1+k_2<2k_3$.
    Hence a cancelling pair at $k_3$ must be one of the following.

    \textbf{Case 3a: $\{k_0,k_4\}$.}
    Then $k_0 + k_4 = ck_3$, but since $k_4 = k_1 +k_2<2k_3$, we must have $c = 1$, so $k_0+k_4 = k_3$.
    Plugging in, $k_3 = k_1+k_2-1$, so $\mathcal{R}_2 = \{-1,k_1,k_1-1,k_1\}$.
    There are now two possible cancelling pairs at $k_2$ which do not violate Lemma \ref{lem:non_cancelling}
    \begin{itemize}
        \item If $\{-1,k_1-1\}$, then $k_1 -2 = ck_2$, which would imply $k_1 = 2$. 
        In terms of $k_2$, the tuple is then $\{2,k_2,k_2+1,k_2+2\}$ which has two even entries, so coprimality fails. 
        \item If $\{k_1,k_1-1\}$, then $2k_1-1=k_2$. 
        In terms of $k_1$, the tuple is $(k_1,2k_1-1,3k_1-2,3k_1-1)$ and $\mathcal{R}_1 = \{-1,-1,-2,-1\}$, so cancelling at $k_1$ gives either $k_1 = 2$ or $k_1 = 3$.  
        For $k_1 = 2$ back-substituting gives $(2,3,4,5)$, which is not pairwise coprime, and for $k_1 = 3$ we get the second anomalous configuration $\boxed{(3,5,7,8)}$.
    \end{itemize}

    \textbf{Case 3b: $\{k_1,k_4\}$.}
    Then $k_1 +k_4 = ck_3$. 
    Using $k_4 = k_1 + k_2$ we get $k_3< k_1 + k_4 < 3k_3$, so $c = 2$. 
    Plugging in, $2k_3 = 2k_1+k_2$, so $k_2 = 2(k_3-k_1) = 2h$ is even, where $h \geq 2$. 
    We have $k_3 = k_1+h$ and $k_4 = k_1+2h$, so $\mathcal{R}_2 = \{-1,k_1,k_1+h,k_1\}$.
    Once again, there are two possible cancelling pairs which do not violate Lemma \ref{lem:non_cancelling}
    \begin{itemize}
        \item If $\{k_1,k_1+h\}$, then $k_2 = 2h \mid2k_1+h$, so $h\mid 2k_1$. $h$ must be coprime to $k_1$, so $h = 2$. 
        Hence $k_2 = 4$ and $k_1 = 3$, and back-substituting gives $\boxed{(3,4,5,7)}$. 
        \item If $\{-1,k_1+h\}$, then since $k_1+h-1 < 3h$, we have $2h = k_1+h-1 = k_2$, so $k_1 = h+1$. 
        In terms of $k_1$, the tuple is $(k_1,2k_1-2,2k_1-1,3k_1-2)$ and $\mathcal{R}_1 = \{-1,-2,-1,-2\}$, so $k_1$ is $2$, $3$, or $4$. 
        $k_1$ cannot be $2$ since $k_1 = h+1$, so either $k_1 = 3$, and back-substituting we get $(3,4,5,7)$ again, or $k_1 = 4$, in which case $k_2 = 6$ is not coprime to $k_1$.
    \end{itemize}

    \textbf{Case 3c: $\{k_2,k_4\}$.}
    Then $k_2 +k_4 = ck_3$. 
    Using $k_4 = k_1+k_2$ we get $k_3<k_2+k_4<3k_3$, so $c = 2$.
    Plugging in, $2k_3 = k_1+2k_2$, so $k_1 = 2(k_3-k_2) = 2h$ is even, and $k_2$ is coprime to $2h$.
    We have $k_3 = k_2+h$ and $k_4 = k_2+2h$, so $\mathcal{R}_2 = \{-1,2h,h,2h\}$.
    There are two possible cancelling pairs not violating Lemma \ref{lem:non_cancelling} once again
    \begin{itemize}
        \item If $\{-1,h\}$, then $h = 1$, since $0\leq h-1<k_2$. In terms of $k_2$, the tuple is $(2,k_2,k_2+1,k_2+2)$, which is not pairwise coprime.
        \item If $\{h,2h\}$, then $k_2 \mid 3h = 3(k_3-k_2)$, so $k_2 = 3$ by coprimality. Then $k_1 = 2$ and back-substituting gives $(2,3,4,5)$, which is not pairwise coprime.
    \end{itemize}
\end{proof}

\subsection{Ruling out anomalous configurations in dimension 5}\label{subsec: proof_of_CMY}
In this subsection, we show how a final topological constraint supplies what we need to rule out the anomalous configurations in small dimensions. 
Roughly speaking, the idea is to think of a Besse contact manifold $(Y,\alpha)$ as the total space of an $S^1$-principal orbibundle over its quotient symplectic orbifold $(X,\omega)$, whose symplectic structure $\omega$ descends from the basic $2$-form $d\alpha$ \cite[Section 3.2]{KL21}. Then we measure its twist by its first Chern number in two ways, one locally, by counting the common zeros of sections above singular points, and one globally, using the fact that $e^n$ generates $H^{2n}_{orb}(X;\Z)\cong\Z$, which contains $H^{2n}(|X|;\Z)$ as a subgroup of index $k_1\dots k_m$. Here $e$ is the orbifold Euler class of the orbibundle $Y\to X$, and $|X|$ is the underlying topological space of $X$. 

\begin{theorem}\label{thm:local-global topological constraints}
    Assume $(Y^{2n+1},\alpha)$ is a pseudofree Besse homotopy sphere with common period $1$. Let $w_{1,j},\dots, w_{n,j}$ be the tangent weights at a singular point $p_j$ of pairwise coprime isotropy orders $k_j$, $j=1, \dots, m$. 
    Then for each $j$, 
    \begin{equation}\label{eq:product_constraint}
        \prod_{i=1}^n w_{i,j}\equiv \prod_{i\not=j} k_i \mod{k_j}\tag{P}
    \end{equation}

\end{theorem}
\begin{proof} 
    The theorem follows from the following chain of equalities, where $w_{i,\ell}^{-1}$ is the inverse modulo $k_\ell$. 
    \[
        \sum_{\ell=1}^m\frac{w_{1,\ell}^{-1}\dots w_{n,\ell}^{-1}}{k_\ell}\equiv\langle (-e)^n, [X]\rangle= \int_{X}\omega^n=\int_Y \alpha\wedge (d\alpha)^n=\frac{1}{k_1\dots k_m} \mod{\Z},
    \]
    where the first equality follows from \cite[Theorem 1.4]{AC19}, the second equality follows from orbifold de Rham theorem \cite[Theorem 1]{Sat56}, the third equality follows from the fact that $\omega$ is the curvature form of $\alpha$ by \cite[Theorem 1.1]{KL21} and $\alpha(R)=1$, the fourth equality follows from the main theorem of the 3-page paper \cite{Lia78} and that $Y$ is a homotopy sphere and $Y$ is oriented by $\alpha\wedge (d\alpha)^n$. Multiplying both sides by $k_1\dots k_mw_{1,j}\dots w_{n,j}$ and reducing modulo $k_j$, only the term $\ell=j$ survives and we get the desired statement. 
\end{proof}

\begin{proof}[Proof Of Theorem \ref{thm:contact_MY}]
    By Theorem \ref{thm:main_result}, there are at most $4$ exceptional orbits. Hence to prove the statement, we just have to rule out these anomalous configurations by Equation \eqref{eq:product_constraint}. We illustrate the strategy for the configuration $(2,3,5,7)$. List the weight equations:
    \begin{align*}
    \begin{cases}
        \on{Red}_7(\{2,3,5,-1\})=\on{Red}_7(\{w_1(\gamma_4),w_2(\gamma_4)\}) \quad \text{for}\quad \gamma_4\\
        \on{Red}_5(\{2,3,2,-1\})=\on{Red}_5(\{w_1(\gamma_3),w_2(\gamma_3)\}) \quad \text{for}\quad \gamma_3\\
        \on{Red}_3(\{2,2,1,-1\})=\on{Red}_3(\{w_1(\gamma_2),w_2(\gamma_2)\}) \quad \text{for}\quad \gamma_2\\
        \on{Red}_2(\{1,1,1,-1\})=\on{Red}_2(\{w_1(\gamma_1),w_2(\gamma_1)\}) \quad \text{for}\quad \gamma_1.
    \end{cases}
    \end{align*}
    Therefore, we get up to cyclic order
    \begin{align*}
        &w_1(\gamma_4)=3, w_2(\gamma_4)=6\\
        &w_1(\gamma_3)=2, w_2(\gamma_3)=4\\
        &w_1(\gamma_2)=2, w_2(\gamma_2)=2\\
        &w_1(\gamma_1)=1, w_2(\gamma_1)=1.
    \end{align*}
    In similar fashion, we compute the left and right hand sides of Equation \eqref{eq:product_constraint} for all three configurations and get Table \ref{tab:product_constraint}. 
    \begin{table}[hh]
    \centering
    \renewcommand{\arraystretch}{1.25}
    \setlength{\tabcolsep}{5pt}
    \begin{tabular}[t]{c|c|c}
        \multicolumn{3}{c}{$(2,3,5,7)$}\\[2pt]
        $k_j$ & $\prod_{i} w_{i,j}$ & $\prod_{i\neq j}k_i$\\\hline
        $2$ & $1$ & $1$\\
        $3$ & $1$ & $1$\\
        $5$ & $\mathbf{3}$ & $\mathbf{2}$\\
        $7$ & $\mathbf{4}$ & $\mathbf{2}$
    \end{tabular}
    \hfill
    \begin{tabular}[t]{c|c|c}
        \multicolumn{3}{c}{$(3,4,5,7)$}\\[2pt]
        $k_j$ & $\prod_{i} w_{i,j}$ & $\prod_{i\neq j}k_i$\\\hline
        $3$ & $2$ & $2$\\
        $4$ & $1$ & $1$\\
        $5$ & $\mathbf{1}$ & $\mathbf{4}$\\
        $7$ & $\mathbf{2}$ & $\mathbf{4}$
    \end{tabular}
    \hfill
    \begin{tabular}[t]{c|c|c}
        \multicolumn{3}{c}{$(3,5,7,8)$}\\[2pt]
        $k_j$ & $\prod_{i} w_{i,j}$ & $\prod_{i\neq j}k_i$\\\hline
        $3$ & $1$ & $1$\\
        $5$ & $\mathbf{2}$ & $\mathbf{3}$\\
        $7$ & $1$ & $1$\\
        $8$ & $1$ & $1$
    \end{tabular}
    \vspace{5mm}
    \caption{The two sides of Theorem \ref{thm:local-global topological constraints} for the three anomalous configurations, as residues modulo $k_j$. Rows where they differ are in bold.}
    \label{tab:product_constraint}
\end{table}

    Clearly, each configuration has some order not satisfying Equation \eqref{eq:product_constraint}, so we are done. 
\end{proof}

\subsection{Dimension 7 And Beyond}
With Equations \eqref{eq:weight_matching} and \eqref{eq:product_constraint}, we form the algorithms written in Appendix \ref{sec:computations} to attack Conjecture \ref{conj:dimension 7 and beyond}. With the help of AI, we obtained the results exhibited in Appendix \ref{sec:computations}. By Proposition \ref{prop:computational}, we have proved Theorem \ref{thm:dimension 7 and beyond}. By Section \ref{subsec:survivor}, we conclude that Equations \eqref{eq:weight_matching} and \eqref{eq:product_constraint} fail to fully solve Conjecture \ref{conj:dimension 7 and beyond}. 

\begin{remark}
    We have also tried to attack Conjecture \ref{conj:dimension 7 and beyond} using the orbifold Riemann-Roch formula, following our original approach using the Kawasaki signature formula. But since the method still couldn't solve the full conjecture, we decided not to include the relevant discussion in this paper. Our honest judgment is that the current constraints, Equations \eqref{eq:weight_matching} and \eqref{eq:product_constraint} are not enough to prove the conjecture. 
\end{remark}

%% file: computational_tests.tex
\section{Computational checks}\label{sec:computations}

In this appendix we give pseudocode for the algorithm of Section \ref{sec:counting}, and list the anomalous configurations that it finds for $n\leq5$.
We then test each of them against the constraint \eqref{eq:product_constraint} of Theorem \ref{thm:local-global topological constraints}.
The outcome is the following.

\begin{proposition}\label{prop:computational}
    For $n\leq5$, no anomalous configuration in dimension $2n+1$ is realized.
    In particular, a Besse contact form on $(S^{2n+1},\xi_{\on{std}})$ with pseudofree Reeb flow has at most $n+1$ exceptional orbits up to dimension $11$.
\end{proposition}

For $n\leq2$ this is proved by hand in Section \ref{sec:counting}.
For $n=3,4,5$ the proof is computer-assisted.
The same method cannot work for all $n$: Example \ref{eg:survivor} gives an anomalous configuration for $n=8$ that satisfies \eqref{eq:product_constraint} at every order.
All computations are in exact arithmetic, and the code and the full lists, as csv files, are in the ancillary files.

\subsection{The algorithm}
Algorithm \ref{alg:anomalous} carries out the elimination described before Proposition \ref{prop:algorithm}.

\begin{algorithm}[ht]
\caption{Anomalous configurations in dimension $2n+1$}\label{alg:anomalous}
\begin{algorithmic}[1]
\Require an integer $n\geq1$; set $m=n+2$ and $k_0=-1$
\Ensure a finite list $\mathcal S$ of systems $(E,C)$, where $E$ consists of linear equations and $C$ of congruences in $k_1,\dots,k_m$
\State $\mathcal S\gets\{(\emptyset,\emptyset)\}$
\For{$i=m,m-1,\dots,1$}\Comment{from the highest order down}
    \State $\mathcal S'\gets\emptyset$
    \ForAll{$(E,C)\in\mathcal S$ and all pairs $\{a,b\}\subset\{0,\dots,m\}\setminus\{i\}$}
        \State use $E$ to write $k_a+k_b=\sum_j\beta_jk_j$ in the orders that are not eliminated\Comment{Step 1}
        \If{$\beta_j\neq0$ for some $j>i$}\Comment{a free variable above $k_i$}
            \State add $(E,\;C\cup\{k_i\mid k_a+k_b\})$ to $\mathcal S'$
        \Else
            \For{$c=1,2,\dots,\big\lfloor\sum_j|\beta_j|\big\rfloor$}\Comment{Step 2, Lemma \ref{lem:multiplier_bound}}
                \State $E'\gets E\cup\{k_a+k_b=ck_i\}$, solved for the highest order that is left in it
                \If{$E'$ does not contradict $2\leq k_1<\dots<k_m$ or pairwise coprimality}
                    \State add $(E',C)$ to $\mathcal S'$
                \EndIf
            \EndFor
        \EndIf
    \EndFor
    \State $\mathcal S\gets\mathcal S'$
\EndFor
\State \Return $\mathcal S$
\end{algorithmic}
\end{algorithm}

By Proposition \ref{prop:algorithm}, the anomalous configurations are the pairwise coprime solutions of the returned systems with $2\leq k_1<\dots<k_m$.

\subsection{Testing Equation (P)}
Recall that $\on{Red}_{k_i}$ deletes cancelling pairs. 
If more than one pair is deleted at $k_i$, the formal tangent weights at $k_i$ are not determined by the isotropy orders, so the left hand side of \eqref{eq:product_constraint} can take several values. 
The next lemma describes what \eqref{eq:product_constraint} says in each case.

\begin{lemma}\label{lem:weights_not_unique}
    Let $(k_1,\dots,k_m)$ be an anomalous configuration, and let $p\geq1$ be the number of cancelling pairs that are deleted from $\mathcal R_i$ to get $\on{Red}_{k_i}(\mathcal R_i)$.
    \begin{enumerate}
        \item If $p=1$, then $\mathcal W_i=\on{Red}_{k_i}(\mathcal R_i)$ is the only choice of formal tangent weights at $k_i$. It satisfies \eqref{eq:product_constraint} at $k_i$ if and only if $a^2\equiv1\mod k_i$ for the deleted pair $\{a,-a\}$.
        \item If $p\geq2$, then there is a choice of formal tangent weights at $k_i$ that satisfies \eqref{eq:product_constraint} at $k_i$.
    \end{enumerate}
\end{lemma}
\begin{proof}
    Let $\{a_1,-a_1\},\dots,\{a_p,-a_p\}$ be the deleted pairs, and let $\rho$ be the product of the elements of $\on{Red}_{k_i}(\mathcal R_i)$, which has $n+2-2p$ elements.
    The product of all elements of $\mathcal R_i$ is $-\prod_{i'\neq i}k_{i'}$, so
    \[
        \prod_{i'\neq i}k_{i'}\equiv-\rho\prod_{s=1}^p(-a_s^2)=(-1)^{p-1}\rho\,(a_1\cdots a_p)^2\mod k_i.
    \]
    A choice of formal tangent weights has $n$ elements and the same reduction as $\mathcal R_i$, so it is $\on{Red}_{k_i}(\mathcal R_i)$ together with $p-1$ pairs $\{u_s,-u_s\}$ of units.
    If $k_i=2$, all products are $1$ and there is nothing to show.
    In general, the product of its elements is $(-1)^{p-1}\rho\,(u_1\cdots u_{p-1})^2$.
    Since $\rho$ is a unit, \eqref{eq:product_constraint} at $k_i$ says that
    \[
        (u_1\cdots u_{p-1})^2\equiv(a_1\cdots a_p)^2\mod k_i.
    \]
    If $p=1$, the left side is $1$, which gives (i).
    If $p\geq2$, we take $u_1=a_1\cdots a_p$ and $u_s=1$ for $s\geq2$.
\end{proof}

By Lemma \ref{lem:weights_not_unique}, only the orders with exactly one cancelling pair can rule out an anomalous configuration.
This gives Algorithm \ref{alg:product}.

\begin{algorithm}[ht]
\caption{Testing Equation \eqref{eq:product_constraint} on an anomalous configuration}\label{alg:product}
\begin{algorithmic}[1]
\Require an anomalous configuration $(k_1,\dots,k_m)$, $m=n+2$
\Ensure the orders $k_i$ at which no choice of formal tangent weights satisfies \eqref{eq:product_constraint}
\State $F\gets\emptyset$
\For{$i=1,\dots,m$}
    \State $\mathcal R\gets\{k_{i'}\text{ mod }k_i:i'\neq i\}\sqcup\{-1\}$ and $p\gets0$
    \While{$\mathcal R$ contains a cancelling pair}
        \State delete one from $\mathcal R$ and set $p\gets p+1$
    \EndWhile\Comment{now $\mathcal R=\on{Red}_{k_i}(\mathcal R_i)$, and $p\geq1$ by Lemma \ref{lem:cancelling_pairs}}
    \If{$p=1$ and $\prod_{w\in\mathcal R}w\not\equiv\prod_{i'\neq i}k_{i'}\mod k_i$}
        \State add $k_i$ to $F$\Comment{$\mathcal W_i=\mathcal R$ is the only choice}
    \EndIf
\EndFor
\State \Return $F$\Comment{if $F\neq\emptyset$, the configuration is not realized}
\end{algorithmic}
\end{algorithm}

\subsection{The anomalous configurations}\label{subsec:appendix anomalous config}
Table \ref{tab:anomalous_overview} lists the anomalous configurations by dimension, and Tables \ref{tab:anomalous_dim7} and \ref{tab:anomalous_dim9} give the details for $n=3$ and $n=4$.
As a check, we also tested every pairwise coprime tuple with orders up to $120$ for $n=5$ directly against Lemma \ref{lem:cancelling_pairs}, and found exactly the configurations in our list.

\begin{table}[ht]
\centering
\small
\renewcommand{\arraystretch}{1.3}
\setlength{\tabcolsep}{4.5pt}
\begin{tabular}{c|c|l|l}
$n$ & dimension & anomalous configurations & status of the list\\ \hline
$1$ & $3$ & none & proved, Proposition \ref{prop:anomalous_dim_3}\\
$2$ & $5$ & $(2,3,5,7)$, $(3,4,5,7)$, $(3,5,7,8)$ & proved, Proposition \ref{prop:anomalous_dim_5}\\
$3$ & $7$ & the family $(3,k,k+1,k+3,2k+3)$, $k\equiv4\mod6$, & computed completely\\
 & & and the $64$ configurations in Table \ref{tab:anomalous_dim7} & \\
$4$ & $9$ & the family $(3,k,k+1,k+3,2k+3,x)$, the $39$ families in & computed completely\\
 & & Table \ref{tab:anomalous_dim9}, and $1272$ single configurations & \\
$5$ & $11$ & $42$ systems with two or three free orders, $1108$ families & computed completely\\
 & & with one free order, and $35941$ single configurations & \\
\end{tabular}
\vspace{5mm}
\caption{The anomalous configurations for $n\leq5$. ``Computed completely'' means that Algorithm \ref{alg:anomalous} was run to the end in exact arithmetic. For $n=4$, $k\equiv4\mod6$ and $x\geq2$ is coprime to the other orders and divides one of $k-1$, $k+2$, $k+4$, $k+6$, $2k+1$, $3k+4$, and the orders are listed up to permutation. The single configurations for $n=4,5$ and the families for $n=5$ are in the ancillary files.}
\label{tab:anomalous_overview}
\end{table}

\begin{table}[ht]
\centering
\small
\renewcommand{\arraystretch}{1.15}
\setlength{\tabcolsep}{12pt}
\begin{tabular}{llll}
$(2,5,7,9,11)$ & $(5,6,7,11,17)$ & $(5,13,17,21,22)$ & $(7,19,25,26,51)$\\
$(2,5,9,11,13)$ & $(5,7,8,9,13)$ & $(6,7,11,17,23)$ & $(7,19,25,31,32)$\\
$(2,7,11,13,15)$ & $(5,7,11,12,17)$ & $(6,7,19,25,31)$ & $(7,19,25,32,51)$\\
$(3,5,7,8,11)$ & $(5,7,11,12,23)$ & $(7,8,11,13,15)$ & $(7,19,25,44,51)$\\
$(3,5,7,8,13)$ & $(5,7,11,16,23)$ & $(7,9,10,13,19)$ & $(7,25,31,37,38)$\\
$(3,5,8,11,13)$ & $(5,7,11,17,18)$ & $(7,9,13,19,20)$ & $(8,9,11,17,25)$\\
$(3,5,8,11,19)$ & $(5,7,11,18,23)$ & $(7,10,11,17,27)$ & $(9,11,13,19,20)$\\
$(3,5,11,14,19)$ & $(5,8,9,11,13)$ & $(7,11,12,17,23)$ & $(9,11,16,17,25)$\\
$(3,5,11,16,19)$ & $(5,8,9,13,17)$ & $(7,11,16,17,23)$ & $(10,11,13,21,31)$\\
$(3,7,13,16,19)$ & $(5,8,13,17,21)$ & $(7,11,16,17,27)$ & $(11,13,20,21,31)$\\
$(4,5,7,9,11)$ & $(5,9,11,13,14)$ & $(7,11,17,23,24)$ & $(11,13,21,31,32)$\\
$(4,5,7,9,13)$ & $(5,9,11,14,19)$ & $(7,12,19,25,31)$ & $(11,18,19,29,47)$\\
$(4,5,9,11,13)$ & $(5,9,14,23,37)$ & $(7,13,18,19,31)$ & $(11,19,28,29,47)$\\
$(4,5,9,13,17)$ & $(5,9,23,28,37)$ & $(7,13,19,31,32)$ & $(11,19,29,47,48)$\\
$(4,5,13,17,21)$ & $(5,9,23,32,37)$ & $(7,17,22,23,29)$ & $(11,29,38,39,49)$\\
$(4,7,11,13,15)$ & $(5,13,16,17,21)$ & $(7,19,24,25,31)$ & $(13,23,34,35,57)$\\
\end{tabular}
\vspace{5mm}
\caption{The $64$ anomalous configurations in dimension $7$ outside the family $(3,k,k+1,k+3,2k+3)$, $k\equiv4\mod6$.}
\label{tab:anomalous_dim7}
\end{table}

\begin{table}[ht]
\centering
\footnotesize
\renewcommand{\arraystretch}{1.2}
\setlength{\tabcolsep}{6pt}
\begin{tabular}{l|l|r}
family & $k$ & smallest $k$\\ \hline
$(3,\,k,\,k+1,\,k+3,\,\tfrac{3}{2}k+2,\,2k+3)$ & $10,\,34,\,46,\,58\ (\mathrm{mod}\ 60)$ & $10$\\
$(3,\,k,\,k+2,\,2k+1,\,3k+1,\,4k+3)$ & $5,\,11,\,17,\,29\ (\mathrm{mod}\ 30)$ & $5$\\
$(3,\,k,\,2k-1,\,3k-2,\,3k-1,\,3k+2)$ & $6\text{ classes }(\mathrm{mod}\ 42)$ & $7$\\
$(3,\,k,\,2k-3,\,3k-5,\,3k-4,\,4k-5)$ & $1,\,7,\,13,\,19\ (\mathrm{mod}\ 30)$ & $7$\\
$(3,\,k,\,2k-3,\,3k-5,\,3k-4,\,5k-8)$ & $11,\,17,\,23,\,29\ (\mathrm{mod}\ 30)$ & $11$\\
$(3,\,k,\,2k-1,\,3k-2,\,5k-4,\,5k-3)$ & $1\ (\mathrm{mod}\ 6)$ & $7$\\
$(3,\,k,\,3k-2,\,4k-3,\,5k-4,\,5k-3)$ & $1\ (\mathrm{mod}\ 6)$ & $7$\\
$(3,\,k,\,3k-2,\,4k-3,\,5k-3,\,8k-5)$ & $11,\,17,\,23,\,29\ (\mathrm{mod}\ 30)$ & $11$\\
$(3,\,k,\,4k-3,\,5k-4,\,6k-5,\,6k-4)$ & $1,\,7,\,13,\,19\ (\mathrm{mod}\ 30)$ & $7$\\
$(5,\,k,\,k+1,\,k+2,\,k+4,\,k+6)$ & $7\ (\mathrm{mod}\ 30)$ & $7$\\
$(5,\,k,\,k+1,\,k+2,\,k+4,\,2k+3)$ & $7\ (\mathrm{mod}\ 30)$ & $7$\\
$(5,\,k,\,k+1,\,k+3,\,k+5,\,2k+3)$ & $12\text{ classes }(\mathrm{mod}\ 210)$ & $8$\\
$(5,\,k,\,k+1,\,k+3,\,2k+1,\,2k+3)$ & $8,\,28\ (\mathrm{mod}\ 30)$ & $8$\\
$(5,\,k,\,k+1,\,k+3,\,2k+1,\,3k+1)$ & $16,\,26\ (\mathrm{mod}\ 30)$ & $16$\\
$(5,\,k,\,k+2,\,2k+1,\,2k+2,\,2k+7)$ & $12\text{ classes }(\mathrm{mod}\ 210)$ & $11$\\
$(5,\,k,\,k+2,\,2k-2,\,2k-1,\,3k-2)$ & $17,\,27\ (\mathrm{mod}\ 30)$ & $17$\\
$(5,\,k,\,k+2,\,2k+1,\,2k+2,\,4k+3)$ & $11\ (\mathrm{mod}\ 30)$ & $11$\\
$(5,\,k,\,k+2,\,2k-1,\,3k-2,\,3k-1)$ & $6\text{ classes }(\mathrm{mod}\ 70)$ & $11$\\
$(5,\,k,\,k+1,\,2k-1,\,3k-1,\,4k-1)$ & $6,\,16\ (\mathrm{mod}\ 30)$ & $6$\\
$(5,\,k,\,k+1,\,2k+5,\,3k+5,\,4k+5)$ & $6\text{ classes }(\mathrm{mod}\ 30)$ & $6$\\
$(5,\,k,\,k+2,\,2k+1,\,3k+1,\,4k+3)$ & $11,\,29\ (\mathrm{mod}\ 30)$ & $11$\\
$(5,\,k,\,k+2,\,2k+1,\,3k+3,\,4k+3)$ & $11\ (\mathrm{mod}\ 30)$ & $11$\\
$(5,\,k,\,2k-3,\,2k-2,\,3k-4,\,4k-5)$ & $7,\,17\ (\mathrm{mod}\ 30)$ & $7$\\
$(5,\,k,\,2k-3,\,3k-5,\,3k-4,\,4k-5)$ & $1,\,7,\,11,\,17\ (\mathrm{mod}\ 30)$ & $7$\\
$(5,\,k,\,2k+3,\,3k+1,\,3k+2,\,4k+1)$ & $24\text{ classes }(\mathrm{mod}\ 210)$ & $7$\\
$(5,\,k,\,2k-3,\,3k-5,\,3k-4,\,5k-8)$ & $1,\,7,\,11,\,17\ (\mathrm{mod}\ 30)$ & $7$\\
$(5,\,k,\,2k-3,\,3k-4,\,4k-5,\,4k-4)$ & $7,\,17\ (\mathrm{mod}\ 30)$ & $7$\\
$(5,\,k,\,2k+3,\,3k+2,\,4k+1,\,4k+2)$ & $13,\,19,\,23,\,29\ (\mathrm{mod}\ 30)$ & $13$\\
$(5,\,k,\,3k-4,\,4k-6,\,4k-5,\,5k-6)$ & $1,\,7,\,11,\,17\ (\mathrm{mod}\ 30)$ & $7$\\
$(5,\,k,\,3k-2,\,4k-3,\,4k-2,\,8k-5)$ & $1,\,11\ (\mathrm{mod}\ 30)$ & $11$\\
$(5,\,k,\,3k-2,\,4k-3,\,5k-3,\,8k-5)$ & $1,\,11,\,13,\,23\ (\mathrm{mod}\ 30)$ & $11$\\
$(5,\,k,\,3k-2,\,4k-3,\,7k-5,\,8k-5)$ & $1,\,11,\,13,\,23\ (\mathrm{mod}\ 30)$ & $11$\\
$(5,\,k,\,4k-3,\,5k-4,\,6k-5,\,6k-4)$ & $1,\,11,\,13,\,23\ (\mathrm{mod}\ 30)$ & $11$\\
$(7,\,k,\,k+1,\,k+2,\,k+4,\,k+8)$ & $9,\,15,\,39\ (\mathrm{mod}\ 42)$ & $9$\\
$(7,\,k,\,k+1,\,k+2,\,k+4,\,2k+1)$ & $9,\,15,\,39\ (\mathrm{mod}\ 42)$ & $9$\\
$(7,\,k,\,k+1,\,k+3,\,k+5,\,2k+3)$ & $24\text{ classes }(\mathrm{mod}\ 210)$ & $8$\\
$(7,\,k,\,k+2,\,k+4,\,2k+1,\,2k+2)$ & $9,\,15,\,39\ (\mathrm{mod}\ 42)$ & $9$\\
$(7,\,k,\,k+2,\,2k-1,\,3k-2,\,3k-1)$ & $12\text{ classes }(\mathrm{mod}\ 70)$ & $9$\\
$(7,\,k,\,2k-3,\,3k-4,\,5k-8,\,5k-7)$ & $6\text{ classes }(\mathrm{mod}\ 42)$ & $11$\\
\end{tabular}
\vspace{5mm}
\caption{The $39$ one-parameter families of anomalous configurations in dimension $9$. The second column gives the residue classes of $k$. Where there are more than four, they are listed in the ancillary files.}
\label{tab:anomalous_dim9}
\end{table}

\subsection{Equation (P) fails for all of them}\label{subsec:appendix equation (P)}
Tables \ref{tab:product_constraint_dim7} and \ref{tab:product_constraint_family7} show the two sides of \eqref{eq:product_constraint} for $n=3$, as Table \ref{tab:product_constraint} does for $n=2$.
Table \ref{tab:product_constraint_dim9} shows them for the infinite families for $n=4$, at one order where they differ.
For the $1272$ single configurations for $n=4$ and all configurations for $n=5$, Algorithm \ref{alg:product} also finds an order where \eqref{eq:product_constraint} fails.
For an infinite family, this is checked for all values of the parameters at once: at an order $k_i$ with exactly one cancelling pair $\{a,-a\}$, Equation \eqref{eq:product_constraint} says that $k_i$ divides $a^2-1$, which leaves finitely many cases.

\begin{table}[p]
\centering
\scriptsize
\renewcommand{\arraystretch}{1.22}
\setlength{\tabcolsep}{2.6pt}
\begin{tabular}[t]{l|ccccc}
configuration & $k_1$ & $k_2$ & $k_3$ & $k_4$ & $k_5$\\ \hline
$(2,5,7,9,11)$ & $1\mid1$ & $1\mid1$ & $\mathbf{6}\mid\mathbf{3}$ & $\mathbf{8}\mid\mathbf{5}$ & $\mathbf{9}\mid\mathbf{3}$\\
$(2,5,9,11,13)$ & $1\mid1$ & $\ast$ & $\mathbf{5}\mid\mathbf{8}$ & $\mathbf{1}\mid\mathbf{4}$ & $\mathbf{7}\mid\mathbf{2}$\\
$(2,7,11,13,15)$ & $1\mid1$ & $6\mid6$ & $\mathbf{7}\mid\mathbf{2}$ & $\mathbf{12}\mid\mathbf{9}$ & $\mathbf{13}\mid\mathbf{7}$\\
$(3,5,7,8,11)$ & $2\mid2$ & $\ast$ & $\ast$ & $3\mid3$ & $\mathbf{9}\mid\mathbf{4}$\\
$(3,5,7,8,13)$ & $1\mid1$ & $\mathbf{1}\mid\mathbf{4}$ & $6\mid6$ & $5\mid5$ & $\mathbf{5}\mid\mathbf{8}$\\
$(3,5,8,11,13)$ & $2\mid2$ & $2\mid2$ & $1\mid1$ & $\mathbf{1}\mid\mathbf{9}$ & $\mathbf{6}\mid\mathbf{7}$\\
$(3,5,8,11,19)$ & $2\mid2$ & $1\mid1$ & $7\mid7$ & $\mathbf{4}\mid\mathbf{3}$ & $\mathbf{4}\mid\mathbf{9}$\\
$(3,5,11,14,19)$ & $2\mid2$ & $3\mid3$ & $\mathbf{7}\mid\mathbf{8}$ & $\mathbf{3}\mid\mathbf{13}$ & $\mathbf{5}\mid\mathbf{11}$\\
$(3,5,11,16,19)$ & $1\mid1$ & $\ast$ & $\mathbf{8}\mid\mathbf{6}$ & $\mathbf{7}\mid\mathbf{15}$ & $\mathbf{2}\mid\mathbf{18}$\\
$(3,7,13,16,19)$ & $1\mid1$ & $\mathbf{3}\mid\mathbf{5}$ & $\mathbf{4}\mid\mathbf{1}$ & $\mathbf{11}\mid\mathbf{3}$ & $\mathbf{4}\mid\mathbf{17}$\\
$(4,5,7,9,11)$ & $1\mid1$ & $2\mid2$ & $\mathbf{5}\mid\mathbf{6}$ & $\ast$ & $\mathbf{10}\mid\mathbf{6}$\\
$(4,5,7,9,13)$ & $3\mid3$ & $\mathbf{4}\mid\mathbf{1}$ & $\mathbf{4}\mid\mathbf{2}$ & $\mathbf{8}\mid\mathbf{2}$ & $\mathbf{4}\mid\mathbf{12}$\\
$(4,5,9,11,13)$ & $3\mid3$ & $3\mid3$ & $\mathbf{1}\mid\mathbf{7}$ & $\mathbf{2}\mid\mathbf{8}$ & $\mathbf{10}\mid\mathbf{4}$\\
$(4,5,9,13,17)$ & $1\mid1$ & $\mathbf{4}\mid\mathbf{1}$ & $\mathbf{4}\mid\mathbf{1}$ & $\mathbf{6}\mid\mathbf{5}$ & $\mathbf{6}\mid\mathbf{11}$\\
$(4,5,13,17,21)$ & $1\mid1$ & $\ast$ & $\mathbf{10}\mid\mathbf{3}$ & $\mathbf{14}\mid\mathbf{3}$ & $\mathbf{19}\mid\mathbf{10}$\\
$(4,7,11,13,15)$ & $3\mid3$ & $5\mid5$ & $\mathbf{3}\mid\mathbf{4}$ & $\mathbf{11}\mid\mathbf{5}$ & $14\mid14$\\
$(5,6,7,11,17)$ & $4\mid4$ & $5\mid5$ & $\mathbf{5}\mid\mathbf{3}$ & $\mathbf{2}\mid\mathbf{6}$ & $\mathbf{16}\mid\mathbf{15}$\\
$(5,7,8,9,13)$ & $\mathbf{3}\mid\mathbf{2}$ & $\ast$ & $7\mid7$ & $\mathbf{7}\mid\mathbf{4}$ & $\mathbf{2}\mid\mathbf{11}$\\
$(5,7,11,12,17)$ & $3\mid3$ & $\mathbf{3}\mid\mathbf{6}$ & $\ast$ & $5\mid5$ & $\mathbf{8}\mid\mathbf{13}$\\
$(5,7,11,12,23)$ & $\ast$ & $\mathbf{1}\mid\mathbf{4}$ & $2\mid2$ & $11\mid11$ & $\mathbf{11}\mid\mathbf{20}$\\
$(5,7,11,16,23)$ & $\ast$ & $\mathbf{6}\mid\mathbf{3}$ & $10\mid10$ & $\mathbf{15}\mid\mathbf{7}$ & $\mathbf{14}\mid\mathbf{19}$\\
$(5,7,11,17,18)$ & $\ast$ & $\mathbf{1}\mid\mathbf{2}$ & $\mathbf{6}\mid\mathbf{7}$ & $11\mid11$ & $\mathbf{5}\mid\mathbf{11}$\\
$(5,7,11,18,23)$ & $\ast$ & $\mathbf{5}\mid\mathbf{6}$ & $3\mid3$ & $\mathbf{11}\mid\mathbf{17}$ & $\mathbf{15}\mid\mathbf{7}$\\
$(5,8,9,11,13)$ & $1\mid1$ & $3\mid3$ & $\mathbf{2}\mid\mathbf{5}$ & $\mathbf{4}\mid\mathbf{5}$ & $\mathbf{5}\mid\mathbf{8}$\\
$(5,8,9,13,17)$ & $\mathbf{3}\mid\mathbf{2}$ & $1\mid1$ & $\mathbf{8}\mid\mathbf{2}$ & $\ast$ & $\mathbf{3}\mid\mathbf{5}$\\
$(5,8,13,17,21)$ & $\ast$ & $5\mid5$ & $\mathbf{7}\mid\mathbf{6}$ & $\mathbf{11}\mid\mathbf{6}$ & $20\mid20$\\
$(5,9,11,13,14)$ & $3\mid3$ & $\mathbf{8}\mid\mathbf{2}$ & $\mathbf{7}\mid\mathbf{6}$ & $1\mid1$ & $\mathbf{11}\mid\mathbf{9}$\\
$(5,9,11,14,19)$ & $4\mid4$ & $5\mid5$ & $\mathbf{10}\mid\mathbf{2}$ & $\mathbf{1}\mid\mathbf{11}$ & $\mathbf{15}\mid\mathbf{14}$\\
$(5,9,14,23,37)$ & $\mathbf{4}\mid\mathbf{1}$ & $8\mid8$ & $\mathbf{3}\mid\mathbf{5}$ & $\mathbf{22}\mid\mathbf{11}$ & $\mathbf{29}\mid\mathbf{23}$\\
$(5,9,23,28,37)$ & $\mathbf{3}\mid\mathbf{2}$ & $7\mid7$ & $\mathbf{21}\mid\mathbf{22}$ & $\mathbf{3}\mid\mathbf{19}$ & $\mathbf{33}\mid\mathbf{9}$\\
$(5,9,23,32,37)$ & $\mathbf{2}\mid\mathbf{3}$ & $8\mid8$ & $\mathbf{1}\mid\mathbf{12}$ & $\mathbf{7}\mid\mathbf{23}$ & $\mathbf{15}\mid\mathbf{5}$\\
$(5,13,16,17,21)$ & $\ast$ & $\mathbf{1}\mid\mathbf{12}$ & $5\mid5$ & $\mathbf{5}\mid\mathbf{12}$ & $\mathbf{10}\mid\mathbf{19}$\\
\end{tabular}
\hfill
\begin{tabular}[t]{l|ccccc}
configuration & $k_1$ & $k_2$ & $k_3$ & $k_4$ & $k_5$\\ \hline
$(5,13,17,21,22)$ & $\ast$ & $\ast$ & $\mathbf{9}\mid\mathbf{8}$ & $13\mid13$ & $\mathbf{13}\mid\mathbf{17}$\\
$(6,7,11,17,23)$ & $5\mid5$ & $\mathbf{2}\mid\mathbf{4}$ & $10\mid10$ & $\mathbf{9}\mid\mathbf{1}$ & $\mathbf{15}\mid\mathbf{11}$\\
$(6,7,19,25,31)$ & $1\mid1$ & $\mathbf{5}\mid\mathbf{3}$ & $\mathbf{2}\mid\mathbf{3}$ & $\mathbf{8}\mid\mathbf{13}$ & $\mathbf{22}\mid\mathbf{17}$\\
$(7,8,11,13,15)$ & $\ast$ & $7\mid7$ & $\mathbf{6}\mid\mathbf{8}$ & $\mathbf{9}\mid\mathbf{10}$ & $\mathbf{7}\mid\mathbf{13}$\\
$(7,9,10,13,19)$ & $\mathbf{3}\mid\mathbf{5}$ & $1\mid1$ & $\mathbf{9}\mid\mathbf{1}$ & $\mathbf{1}\mid\mathbf{10}$ & $\mathbf{4}\mid\mathbf{1}$\\
$(7,9,13,19,20)$ & $\mathbf{6}\mid\mathbf{3}$ & $\ast$ & $\mathbf{2}\mid\mathbf{7}$ & $2\mid2$ & $\mathbf{9}\mid\mathbf{1}$\\
$(7,10,11,17,27)$ & $\mathbf{3}\mid\mathbf{6}$ & $3\mid3$ & $\mathbf{7}\mid\mathbf{10}$ & $\mathbf{9}\mid\mathbf{16}$ & $\mathbf{4}\mid\mathbf{22}$\\
$(7,11,12,17,23)$ & $\ast$ & $9\mid9$ & $11\mid11$ & $\mathbf{1}\mid\mathbf{2}$ & $\mathbf{19}\mid\mathbf{22}$\\
$(7,11,16,17,23)$ & $\mathbf{3}\mid\mathbf{6}$ & $\ast$ & $11\mid11$ & $\mathbf{7}\mid\mathbf{14}$ & $\mathbf{20}\mid\mathbf{14}$\\
$(7,11,16,17,27)$ & $\mathbf{2}\mid\mathbf{4}$ & $\mathbf{9}\mid\mathbf{5}$ & $15\mid15$ & $\mathbf{11}\mid\mathbf{12}$ & $\mathbf{16}\mid\mathbf{19}$\\
$(7,11,17,23,24)$ & $\mathbf{1}\mid\mathbf{2}$ & $7\mid7$ & $\mathbf{2}\mid\mathbf{4}$ & $21\mid21$ & $11\mid11$\\
$(7,12,19,25,31)$ & $\mathbf{3}\mid\mathbf{6}$ & $7\mid7$ & $\mathbf{4}\mid\mathbf{6}$ & $\mathbf{16}\mid\mathbf{1}$ & $\mathbf{11}\mid\mathbf{3}$\\
$(7,13,18,19,31)$ & $\mathbf{5}\mid\mathbf{3}$ & $\mathbf{1}\mid\mathbf{10}$ & $13\mid13$ & $\mathbf{13}\mid\mathbf{10}$ & $\mathbf{22}\mid\mathbf{29}$\\
$(7,13,19,31,32)$ & $\mathbf{5}\mid\mathbf{3}$ & $\mathbf{9}\mid\mathbf{12}$ & $\mathbf{2}\mid\mathbf{3}$ & $24\mid24$ & $\mathbf{7}\mid\mathbf{31}$\\
$(7,17,22,23,29)$ & $6\mid6$ & $\mathbf{9}\mid\mathbf{4}$ & $19\mid19$ & $\mathbf{7}\mid\mathbf{22}$ & $\mathbf{15}\mid\mathbf{10}$\\
$(7,19,24,25,31)$ & $\mathbf{6}\mid\mathbf{5}$ & $\mathbf{8}\mid\mathbf{12}$ & $19\mid19$ & $\mathbf{7}\mid\mathbf{2}$ & $\mathbf{21}\mid\mathbf{6}$\\
$(7,19,25,26,51)$ & $\mathbf{1}\mid\mathbf{4}$ & $\mathbf{8}\mid\mathbf{3}$ & $8\mid8$ & $\mathbf{25}\mid\mathbf{3}$ & $\mathbf{20}\mid\mathbf{5}$\\
$(7,19,25,31,32)$ & $\mathbf{1}\mid\mathbf{2}$ & $\ast$ & $\mathbf{1}\mid\mathbf{11}$ & $8\mid8$ & $\mathbf{19}\mid\mathbf{3}$\\
$(7,19,25,32,51)$ & $\mathbf{5}\mid\mathbf{6}$ & $\mathbf{4}\mid\mathbf{11}$ & $6\mid6$ & $\mathbf{23}\mid\mathbf{7}$ & $\mathbf{29}\mid\mathbf{14}$\\
$(7,19,25,44,51)$ & $\mathbf{6}\mid\mathbf{3}$ & $\mathbf{15}\mid\mathbf{8}$ & $2\mid2$ & $\mathbf{39}\mid\mathbf{43}$ & $\mathbf{35}\mid\mathbf{32}$\\
$(7,25,31,37,38)$ & $\mathbf{1}\mid\mathbf{2}$ & $\mathbf{8}\mid\mathbf{2}$ & $\mathbf{13}\mid\mathbf{3}$ & $23\mid23$ & $\mathbf{25}\mid\mathbf{9}$\\
$(8,9,11,17,25)$ & $3\mid3$ & $\mathbf{8}\mid\mathbf{5}$ & $\mathbf{1}\mid\mathbf{9}$ & $\mathbf{14}\mid\mathbf{12}$ & $\mathbf{1}\mid\mathbf{14}$\\
$(9,11,13,19,20)$ & $7\mid7$ & $\mathbf{5}\mid\mathbf{9}$ & $\mathbf{5}\mid\mathbf{11}$ & $14\mid14$ & $13\mid13$\\
$(9,11,16,17,25)$ & $\mathbf{7}\mid\mathbf{1}$ & $\mathbf{6}\mid\mathbf{7}$ & $11\mid11$ & $\mathbf{11}\mid\mathbf{7}$ & $\mathbf{13}\mid\mathbf{3}$\\
$(10,11,13,21,31)$ & $3\mid3$ & $\mathbf{10}\mid\mathbf{7}$ & $\mathbf{7}\mid\mathbf{6}$ & $\mathbf{17}\mid\mathbf{20}$ & $\mathbf{12}\mid\mathbf{22}$\\
$(11,13,20,21,31)$ & $\mathbf{9}\mid\mathbf{3}$ & $\mathbf{1}\mid\mathbf{12}$ & $13\mid13$ & $\mathbf{13}\mid\mathbf{19}$ & $\mathbf{6}\mid\mathbf{13}$\\
$(11,13,21,31,32)$ & $\mathbf{10}\mid\mathbf{7}$ & $\mathbf{12}\mid\mathbf{1}$ & $\mathbf{4}\mid\mathbf{1}$ & $27\mid27$ & $\mathbf{13}\mid\mathbf{5}$\\
$(11,18,19,29,47)$ & $\mathbf{6}\mid\mathbf{10}$ & $17\mid17$ & $\mathbf{11}\mid\mathbf{17}$ & $\mathbf{6}\mid\mathbf{1}$ & $\mathbf{26}\mid\mathbf{11}$\\
$(11,19,28,29,47)$ & $\mathbf{2}\mid\mathbf{7}$ & $\mathbf{15}\mid\mathbf{18}$ & $23\mid23$ & $\mathbf{19}\mid\mathbf{8}$ & $\mathbf{10}\mid\mathbf{38}$\\
$(11,19,29,47,48)$ & $\ast$ & $\mathbf{4}\mid\mathbf{1}$ & $\mathbf{16}\mid\mathbf{22}$ & $45\mid45$ & $\mathbf{11}\mid\mathbf{35}$\\
$(11,29,38,39,49)$ & $\mathbf{9}\mid\mathbf{5}$ & $\mathbf{6}\mid\mathbf{22}$ & $13\mid13$ & $\mathbf{11}\mid\mathbf{8}$ & $\mathbf{45}\mid\mathbf{6}$\\
$(13,23,34,35,57)$ & $\mathbf{1}\mid\mathbf{12}$ & $\mathbf{18}\mid\mathbf{16}$ & $9\mid9$ & $\mathbf{23}\mid\mathbf{2}$ & $\mathbf{1}\mid\mathbf{16}$\\
\end{tabular}
\vspace{5mm}
\caption{The two sides of Theorem \ref{thm:local-global topological constraints} for the $64$ anomalous configurations in Table \ref{tab:anomalous_dim7}. The column $k_j$ contains $\prod_iw_{i,j}\mid\prod_{i\neq j}k_i$ as residues modulo $k_j$, in bold where they differ. An asterisk means that the formal tangent weights at $k_j$ are not unique and can be chosen such that \eqref{eq:product_constraint} holds there, see Lemma \ref{lem:weights_not_unique}. Every row has an entry in bold, so none of these configurations is realized.}
\label{tab:product_constraint_dim7}
\end{table}

\begin{table}[ht]
\centering
\renewcommand{\arraystretch}{1.35}
\setlength{\tabcolsep}{7pt}
\begin{tabular}{c|c|c|c}
\multicolumn{4}{c}{$(3,k,k+1,k+3,2k+3)$, \ $k\equiv4\mod6$}\\[2pt]
$k_j$ & $w_{1,j},w_{2,j},w_{3,j}$ & $\prod_iw_{i,j}$ & $\prod_{i\neq j}k_i$\\ \hline
$3$ & $w,-w,2$ & $1$ & $1$\\
$k$ & $3,3,3$ & $27$ & $27$\\
$k+1$ & $3,2,-1$ & $-6$ & $-6$\\
$k+3$ & $-2,-3,-1$ & $\mathbf{-6}$ & $\mathbf{-54}$\\
$2k+3$ & $3,-\tfrac12,-1$ & $\mathbf{\tfrac32}$ & $\mathbf{\tfrac{27}8}$
\end{tabular}
\vspace{5mm}
\caption{The two sides of Theorem \ref{thm:local-global topological constraints} for the infinite family in dimension $7$, as residues modulo $k_j$, where $\frac12$ is the inverse of $2$. At $k+3$ they differ by $48$. Since $k+3\geq7$ is odd and coprime to $3$, it does not divide $48$, and no second pair cancels there. So no member of the family is realized.}
\label{tab:product_constraint_family7}
\end{table}

\begin{table}[p]
\centering
\footnotesize
\renewcommand{\arraystretch}{1.22}
\setlength{\tabcolsep}{5pt}
\begin{tabular}{l|l|c|c|r}
family, $k_j$ underlined & $w_{1,j},\dots,w_{4,j}$ & $\prod_iw_{i,j}$ & $\prod_{i\neq j}k_i$ & $N$\\ \hline
$(3,\,k,\,k+1,\,k+3,\,\underline{2k+3},\,x)$ & $3,-\tfrac12,-1,x$ & $\mathbf{\tfrac32x}$ & $\mathbf{\tfrac{27}8x}$ & $5$\\ \hline
$(3,\,k,\,k+1,\,\underline{k+3},\,\tfrac{3}{2}k+2,\,2k+3)$ & $-1,-2,-\tfrac{5}{2},-3$ & $\mathbf{15}$ & $\mathbf{135}$ & $8$\\
$(3,\,k,\,k+2,\,2k+1,\,\underline{3k+1},\,4k+3)$ & $-1,3,\tfrac{5}{3},\tfrac{5}{3}$ & $\mathbf{-\tfrac{25}{3}}$ & $\mathbf{-\tfrac{25}{27}}$ & $8$\\
$(3,\,\underline{k},\,2k-1,\,3k-2,\,3k-1,\,3k+2)$ & $-1,3,-1,-1$ & $\mathbf{-3}$ & $\mathbf{-12}$ & $3$\\
$(3,\,\underline{k},\,2k-3,\,3k-5,\,3k-4,\,4k-5)$ & $-1,-5,-4,-5$ & $\mathbf{100}$ & $\mathbf{900}$ & $8$\\
$(3,\,\underline{k},\,2k-3,\,3k-5,\,3k-4,\,5k-8)$ & $-1,-5,-4,-8$ & $\mathbf{160}$ & $\mathbf{1440}$ & $8$\\
$(3,\,\underline{k},\,2k-1,\,3k-2,\,5k-4,\,5k-3)$ & $-1,-1,-2,-4$ & $\mathbf{8}$ & $\mathbf{72}$ & $8$\\
$(3,\,k,\,3k-2,\,4k-3,\,5k-4,\,\underline{5k-3})$ & $-1,3,-\tfrac{1}{5},-1$ & $\mathbf{-\tfrac{3}{5}}$ & $\mathbf{-\tfrac{27}{125}}$ & $16$\\
$(3,\,\underline{k},\,3k-2,\,4k-3,\,5k-3,\,8k-5)$ & $-1,-2,-3,-5$ & $\mathbf{30}$ & $\mathbf{270}$ & $8$\\
$(3,\,\underline{k},\,4k-3,\,5k-4,\,6k-5,\,6k-4)$ & $-1,-4,-5,-4$ & $\mathbf{80}$ & $\mathbf{720}$ & $8$\\
$(5,\,k,\,k+1,\,k+2,\,\underline{k+4},\,k+6)$ & $-1,5,-4,-3$ & $\mathbf{-60}$ & $\mathbf{-240}$ & $3$\\
$(5,\,k,\,k+1,\,\underline{k+2},\,k+4,\,2k+3)$ & $-1,5,-1,-1$ & $\mathbf{-5}$ & $\mathbf{-20}$ & $3$\\
$(5,\,k,\,k+1,\,\underline{k+3},\,k+5,\,2k+3)$ & $-1,5,-3,-3$ & $\mathbf{-45}$ & $\mathbf{-180}$ & $3$\\
$(5,\,k,\,k+1,\,\underline{k+3},\,2k+1,\,2k+3)$ & $-1,-3,-2,-3$ & $\mathbf{18}$ & $\mathbf{450}$ & $24$\\
$(5,\,k,\,\underline{k+1},\,k+3,\,2k+1,\,3k+1)$ & $-1,5,-1,-1$ & $\mathbf{-5}$ & $\mathbf{-20}$ & $3$\\
$(5,\,k,\,\underline{k+2},\,2k+1,\,2k+2,\,2k+7)$ & $-1,5,-2,-2$ & $\mathbf{-20}$ & $\mathbf{-180}$ & $8$\\
$(5,\,\underline{k},\,k+2,\,2k-2,\,2k-1,\,3k-2)$ & $-1,5,-1,-2$ & $\mathbf{-10}$ & $\mathbf{-40}$ & $3$\\
$(5,\,k,\,\underline{k+2},\,2k+1,\,2k+2,\,4k+3)$ & $-1,-2,-3,-2$ & $\mathbf{12}$ & $\mathbf{300}$ & $24$\\
$(5,\,\underline{k},\,k+2,\,2k-1,\,3k-2,\,3k-1)$ & $-1,5,-1,-1$ & $\mathbf{-5}$ & $\mathbf{-20}$ & $3$\\
$(5,\,k,\,k+1,\,2k-1,\,\underline{3k-1},\,4k-1)$ & $-1,5,\tfrac{4}{3},\tfrac{1}{3}$ & $\mathbf{-\tfrac{20}{9}}$ & $\mathbf{-\tfrac{20}{81}}$ & $8$\\
$(5,\,k,\,k+1,\,\underline{2k+5},\,3k+5,\,4k+5)$ & $-1,-\tfrac{5}{2},-\tfrac{3}{2},-\tfrac{5}{2}$ & $\mathbf{\tfrac{75}{8}}$ & $\mathbf{\tfrac{1875}{8}}$ & $24$\\
$(5,\,k,\,\underline{k+2},\,2k+1,\,3k+1,\,4k+3)$ & $-1,-2,-3,-5$ & $\mathbf{30}$ & $\mathbf{750}$ & $24$\\
$(5,\,k,\,\underline{k+2},\,2k+1,\,3k+3,\,4k+3)$ & $-1,-2,-3,-3$ & $\mathbf{18}$ & $\mathbf{450}$ & $24$\\
$(5,\,k,\,2k-3,\,2k-2,\,3k-4,\,\underline{4k-5})$ & $-1,5,\tfrac{5}{4},-\tfrac{1}{4}$ & $\mathbf{\tfrac{25}{16}}$ & $\mathbf{\tfrac{25}{64}}$ & $3$\\
$(5,\,k,\,2k-3,\,3k-5,\,\underline{3k-4},\,4k-5)$ & $-1,5,\tfrac{4}{3},-1$ & $\mathbf{\tfrac{20}{3}}$ & $\mathbf{\tfrac{20}{27}}$ & $8$\\
$(5,\,k,\,\underline{2k+3},\,3k+1,\,3k+2,\,4k+1)$ & $-1,-\tfrac{3}{2},-\tfrac{7}{2},-\tfrac{5}{2}$ & $\mathbf{\tfrac{105}{8}}$ & $\mathbf{\tfrac{2625}{8}}$ & $24$\\
$(5,\,k,\,\underline{2k-3},\,3k-5,\,3k-4,\,5k-8)$ & $-1,5,\tfrac{3}{2},-\tfrac{1}{2}$ & $\mathbf{\tfrac{15}{4}}$ & $\mathbf{\tfrac{15}{16}}$ & $3$\\
$(5,\,k,\,2k-3,\,\underline{3k-4},\,4k-5,\,4k-4)$ & $-1,5,\tfrac{4}{3},\tfrac{4}{3}$ & $\mathbf{-\tfrac{80}{9}}$ & $\mathbf{-\tfrac{80}{81}}$ & $8$\\
$(5,\,k,\,\underline{2k+3},\,3k+2,\,4k+1,\,4k+2)$ & $-1,-\tfrac{3}{2},-\tfrac{5}{2},-4$ & $\mathbf{15}$ & $\mathbf{375}$ & $24$\\
$(5,\,k,\,3k-4,\,4k-6,\,\underline{4k-5},\,5k-6)$ & $-1,5,\tfrac{5}{4},-1$ & $\mathbf{\tfrac{25}{4}}$ & $\mathbf{\tfrac{25}{64}}$ & $15$\\
$(5,\,\underline{k},\,3k-2,\,4k-3,\,4k-2,\,8k-5)$ & $-1,-2,-3,-2$ & $\mathbf{12}$ & $\mathbf{300}$ & $24$\\
$(5,\,\underline{k},\,3k-2,\,4k-3,\,5k-3,\,8k-5)$ & $-1,-2,-3,-3$ & $\mathbf{18}$ & $\mathbf{450}$ & $24$\\
$(5,\,\underline{k},\,3k-2,\,4k-3,\,7k-5,\,8k-5)$ & $-1,-2,-3,-5$ & $\mathbf{30}$ & $\mathbf{750}$ & $24$\\
$(5,\,\underline{k},\,4k-3,\,5k-4,\,6k-5,\,6k-4)$ & $-1,-3,-4,-4$ & $\mathbf{48}$ & $\mathbf{1200}$ & $24$\\
$(7,\,k,\,k+1,\,\underline{k+2},\,k+4,\,k+8)$ & $-1,7,-1,6$ & $\mathbf{42}$ & $\mathbf{168}$ & $3$\\
$(7,\,k,\,k+1,\,\underline{k+2},\,k+4,\,2k+1)$ & $-1,7,-1,-3$ & $\mathbf{-21}$ & $\mathbf{-84}$ & $3$\\
$(7,\,k,\,k+1,\,\underline{k+3},\,k+5,\,2k+3)$ & $-1,7,-3,-3$ & $\mathbf{-63}$ & $\mathbf{-252}$ & $3$\\
$(7,\,k,\,\underline{k+2},\,k+4,\,2k+1,\,2k+2)$ & $-1,7,-3,-2$ & $\mathbf{-42}$ & $\mathbf{-168}$ & $3$\\
$(7,\,\underline{k},\,k+2,\,2k-1,\,3k-2,\,3k-1)$ & $-1,7,-1,-1$ & $\mathbf{-7}$ & $\mathbf{-28}$ & $3$\\
$(7,\,k,\,\underline{2k-3},\,3k-4,\,5k-8,\,5k-7)$ & $-1,7,\tfrac{3}{2},\tfrac{1}{2}$ & $\mathbf{-\tfrac{21}{4}}$ & $\mathbf{-\tfrac{21}{16}}$ & $3$\\
\end{tabular}
\vspace{5mm}
\caption{The two sides of Theorem \ref{thm:local-global topological constraints} at one order $k_j$ for the infinite families in dimension $9$ (Tables \ref{tab:anomalous_overview} and \ref{tab:anomalous_dim9}), as residues modulo $k_j$, where fractions stand for products with inverses. No second pair cancels at $k_j$, so the formal tangent weights there are unique, and the two sides can only agree if $k_j$ divides $N$, which does not happen for any member. So no member of these families is realized.}
\label{tab:product_constraint_dim9}
\end{table}

\subsection{A configuration that satisfies Equation (P)}\label{subsec:survivor}
Equation \eqref{eq:product_constraint} does not rule out all anomalous configurations in high dimensions.

\begin{example}\label{eg:survivor}
    Let $n=8$ and consider
    \[
        (29,41,56,83,125,139,153,167,181,209).
    \]
    These $m=10$ integers are pairwise coprime, and Table \ref{tab:survivor} gives all cancelling pairs that are deleted at each of them, so the configuration is anomalous by Lemma \ref{lem:cancelling_pairs}.
    At $41$, $56$ and $209$ exactly one pair $\{a,-a\}$ is deleted, and $a^2\equiv1$ there.
    At the other seven orders two pairs are deleted.
    By Lemma \ref{lem:weights_not_unique}, there is a choice of formal tangent weights that satisfies \eqref{eq:product_constraint} at every order.
\end{example}

We do not know whether this configuration is realized.
The example only shows that \eqref{eq:weight_matching} and \eqref{eq:product_constraint} together do not exclude it, so a different constraint is needed to improve the bound of Theorem \ref{thm:main_result} to $n+1$ in all dimensions.

\begin{table}[ht]
\centering
\renewcommand{\arraystretch}{1.25}
\setlength{\tabcolsep}{8pt}
\begin{tabular}{c|l|l}
$k_j$ & deleted cancelling pairs & \textup{(P)} at $k_j$\\ \hline
$29$ & $139+209=12\cdot29$, \ $167+181=12\cdot29$ & weights not unique\\
$41$ & $-1+83=2\cdot41$ & $(-1)^2\equiv1$\\
$56$ & $29+83=2\cdot56$ & $29^2\equiv1$\\
$83$ & $41+125=2\cdot83$, \ $-1+167=2\cdot83$ & weights not unique\\
$125$ & $41+209=2\cdot125$, \ $83+167=2\cdot125$ & weights not unique\\
$139$ & $56+83=139$, \ $125+153=2\cdot139$ & weights not unique\\
$153$ & $125+181=2\cdot153$, \ $139+167=2\cdot153$ & weights not unique\\
$167$ & $125+209=2\cdot167$, \ $153+181=2\cdot167$ & weights not unique\\
$181$ & $56+125=181$, \ $153+209=2\cdot181$ & weights not unique\\
$209$ & $56+153=209$ & $56^2\equiv1$
\end{tabular}
\vspace{5mm}
\caption{The cancelling pairs of the configuration in Example \ref{eg:survivor}, where $-1=k_0$. Where one pair is deleted, \eqref{eq:product_constraint} holds because the square of its elements is $1$. Where two pairs are deleted, the formal tangent weights can be chosen such that \eqref{eq:product_constraint} holds.}
\label{tab:survivor}
\end{table}

\clearpage